\documentclass[a4paper, 10pt]{article}
\usepackage{mathpaper}
\usepackage{mathshort}
\usepackage{tikz-cd}
\usepackage{tgpagella}
\usepackage[T1]{fontenc}
\newcommand{\Ccgk}{\Cc(G \sslash K)}
\newcommand{\Normo}[1]{\Norm{#1}_{(0)}}
\newcommand{\Nbar}{\overline{N}}
\allowdisplaybreaks

\title{Tempered induced representations}
\author{Siwei Liang}
\date{\today}

\begin{document}
    \maketitle
    \begin{abstract}
        We study the temperedness property of induced unitary representations of almost algebraic real Lie groups. We establish a Levi-domination principle, extending the Cowling--Haagerup--Howe decay estimates to Levi-tempered representations of nonreductive groups. As a corollary, we prove a conjecture of Benoist--Kobayashi. More generally, we characterize the Levi-temperedness of induced unitary representations in terms of exponential decay and weighted integrability of matrix coefficients of the inducing representation.
        Our approach combines Mackey analysis, domination estimates for oscillator-type representations, and equivariant local sections of reductive homogeneous spaces.
    \end{abstract}
    \tableofcontents
    \section{Introduction}

\subsection{Background and motivation}\label{subsec: background}

\subsubsection*{Spectral theory of homogeneous spaces}
Let $G$ be a real reductive group and $H<G$ a closed subgroup.
A basic problem in harmonic analysis on $G/H$ is to decompose the quasi-regular representation $\lambda_{G/H}$ on $\rmL^2(G/H)$ into irreducible unitary representations of $G$.
Building on the pioneering work of Harish-Chandra, Gelfand and others, the Plancherel theory has been extensively developed for reductive symmetric spaces \cite{delorme1998formule,ban-schlichtkrull2005the-plancherel-1,ban-schlichtkrull2005the-plancherel-2}, and more generally, real spherical spaces \cite{knop-krotz2017the-tempered,delorme-knop2021plancherel}.

One may first ask which irreducible unitary representations of $G$ are weakly contained in $\lambda_{G/H}$, \emph{i.e.} the support of $\lambda_{G/H}$.
In general, the Plancherel formula does not suffice to entirely describe the support.
For a class of symmetric spaces called \emph{well-tempered}, the recent work \cite{afgoustidis-hochs2026well-tempered} described the support in terms of characters of Cartan subgroups.
For more general homogeneous spaces, information on the asymptotic support has been obtained by studying wave-front sets \cite{harris-he2016wave,harris-weich2017wave,harris-oshima2024on-the-asymptotic}.

We are concerned with a coarser question:
when is the support of $\rmL^2(G/H)$ contained in the tempered dual of $G$?
Equivalently, when is $\lambda_{G/H}$ tempered?
In this work, we address the same question for induced unitary representations of $G$.

\subsubsection*{Temperedness and coefficient decay}
    A unitary representation $(\pi,\scrV)$ of a locally compact group $G$ is said to be \emph{tempered} if it is weakly contained in the regular representation $(\lambda_G,\rmL^2(G))$.
    Equivalently, every diagonal matrix coefficient of $\pi$ can be approximated uniformly on compacta by finite sums of diagonal matrix coefficients of $\lambda_G$.

    For real reductive groups, temperedness can be characterized by the decay of matrix coefficients.
    If $G$ is real reductive, then the derived subgroup $[G^\circ, G^\circ]$ is a connected semisimple Lie group with finite center, possibly trivial.
    Here and below, we denote by $G^\circ$ the identity component of $G$ and write $\rmL^{2+}\coloneq\bigcap_{p>2}\rmL^p$.

\begin{theorem}[{Cowling--Haagerup--Howe \cite{cowling-haagerup1988almost}}]\label{thm chh}
    Let $G$ be a real reductive group and $K<G$ be a maximal compact subgroup. For a unitary representation $(\pi,\scrV)$ of $G$, TFAE:
    \begin{enumerate}
        \item{[temperedness]} $(\pi,\scrV)$ is tempered.
        \item{[uniform decay]} For all $K$-finite vectors $\bfv,\bfw\in\scrV$ and all $g\in G$, one has
        \begin{equation*}
            \modinn{\pi(g)\bfv,\bfw} \leq \sqrt{\dim\langle{\pi(K)\bfv}\rangle \dim\langle{\pi(K)\bfw}\rangle} \Norm{\bfv}\Norm{\bfw} \Xi_0^G(g),
        \end{equation*}
        where $\Xi_0^G$ is the Harish-Chandra spherical function of $(G,K)$.
        \item{[$\rmL^{2+}$-integrability]} There is a total subset $\scrV_0\subset\scrV$ such that for all $\bfv\in\scrV_0$, one has
        \begin{equation*}
            \inn{\pi(\cdot)\bfv,\bfv} \in \rmL^{2+}([G^\circ, G^\circ]).\qedineq
        \end{equation*}
    \end{enumerate}
\end{theorem}

For noncompact simple Lie groups with finite center, the spectral gap of $\pi$ can be measured by the minimal integer $m\geq 1$ for which $\pi^{\otimes m}$ is tempered, \emph{cf.}~\cite{nevo1998spectral}.
In this sense, tempered representations have ``maximal spectral gap''.

\subsubsection*{Geometric temperedness criteria}
For a noncompact simple real algebraic group $G$ and an algebraic subgroup $H$ of strictly lower dimension, it is known that $\lambda_{G/H}$ always has a spectral gap, \emph{cf.}~\cite[Lem~6.5]{einsiedler-margulis2009effective}.
Motivated by this, Benoist--Kobayashi \cite{benoist-kobayashi2015tempered,benoist-kobayashi2022tempered2,benoist-kobayashi2021tempered3,benoist-kobayashi2023tempered4} carried out a systematic study of the temperedness of $\rmL^2(G/H)$ for algebraic subgroups.
They introduced the following ``rho-function'', which measures the exponential expansion and contraction of a linear action.

\begin{definition}\label{def: spectral growth function}
    The \emph{spectral growth function} $\varrho_V\colon \End(V)\to [0,\infty)$ associated with a real vector space $V\cong \bbR^d$ is defined by
    \begin{equation*}
        \varrho_V(X) \coloneq \frac{1}{2}\sum_{j=1}^d \norm{\Re\lambda_j}\qquad (X\in\End(V)),
    \end{equation*}
    where $\lambda_1,\dots, \lambda_d$ are the complex eigenvalues of $X$, counted with multiplicity.

    Given a linear representation $\alpha\colon L\to\GL(V)$ of a real Lie group $L$, we denote again by $\varrho_V$ the pullback of $\varrho_V$ to $\Lie(L)$ by the derived representation $\dif\alpha$.
    When $V$ arises from Lie algebras, the action is understood to be induced by the adjoint action.
\end{definition}

In \cite{benoist-kobayashi2015tempered,benoist-kobayashi2022tempered2}, Benoist--Kobayashi showed for a real reductive group $G$ and a closed subgroup $H<G$ with finitely many connected components,
\begin{equation}\label{eq thm: bk criterion, G reductive}
    \text{$\lambda_{G/H}$ is $G$-tempered} \iff \text{$\varrho_{\hlie}\leq \varrho_{\glie/\hlie}$ on $\hlie$}.
\end{equation}
For discrete subgroups, the inequality in \eqref{eq thm: bk criterion, G reductive} is vacuous since $\hlie=0$.
In higher rank, a criterion in terms of Quint's growth indicator function \cite{quint2002divergence} was obtained for Anosov subgroups by Edwards--Oh \cite{edwards-oh2023temperedness} and Lee--Oh \cite{lee-oh2024dichotomy}, and for general discrete subgroups by Lutsko--Weich--Wolf \cite{lutsko-weich2026polyhedral}.
In the author's joint work \cite{benoist-liang2025on-the-rate} with Benoist, their criterion was unified with \eqref{eq thm: bk criterion, G reductive} and extended to arbitrary closed subgroups.

\subsubsection*{From homogeneous spaces to induced representations}
We denote by $\Ind_{\bullet}^{\bullet}$ the normalized unitary induction.
A key step in Benoist--Kobayashi's proof of \eqref{eq thm: bk criterion, G reductive} is to pass through intermediate parabolic subgroups.
Indeed, if $H$ is contained in a parabolic subgroup $Q=LU$ of $G$, then induction in stages gives $\lambda_{G/H}\cong \Ind_Q^G\lambda_{Q/H}$.
One is thus led to study $\lambda_{Q/H}$ as a representation of the Levi factor $L$ of the parabolic $Q$.

More generally, let $G=LU$ be a real algebraic Lie group and $H=SV$ an algebraic subgroup, with Levi decompositions chosen so that $S<L$.
We say that a unitary representation of $G$ is \emph{$L$-tempered} or \emph{Levi-tempered} if its restriction to $L$ (or equivalently to the semisimple group $[L^\circ,L^\circ]$) is tempered.
Benoist--Kobayashi \cite[Thm~1.1]{benoist-kobayashi2023tempered4} proved
\begin{equation}\label{eq thm: bk criterion, LU}
    \text{$\lambda_{G/H}$ is $L$-tempered} \iff \text{$\varrho_{\llie}\leq 2\varrho_{\glie/\hlie}$ on $\slie$}.
\end{equation}

Let us return to the case $H<Q=LU<G$, where $G$ is reductive and $Q$ is parabolic.
Assume $H=SV$ is algebraic with $S<L$.
Since $\glie/\mathfrak q$ is dual to $\ulie$ as an $L$-module, one has the equality $\varrho_{\glie/\hlie}-\varrho_{\hlie}=2\varrho_{\mathfrak q/\hlie}-\varrho_{\llie}$ on $\slie$.
Comparing \eqref{eq thm: bk criterion, G reductive} with \eqref{eq thm: bk criterion, LU} for $Q/H$, one is led to ask whether the $G$-temperedness of $\Ind_Q^G\lambda_{Q/H}$ is equivalent to the $L$-temperedness of $\lambda_{Q/H}$.
Benoist--Kobayashi conjectured that the equivalence holds for arbitrary unitary representations of $Q$ in place of $\lambda_{Q/H}$.

\begin{conjecture}[Benoist--Kobayashi {\cite[Conj~5.11]{benoist-kobayashi2023tempered4}}]\label{conj bk: parabolic induction}
    Let $G$ be a real reductive group and $Q=LU$ a parabolic subgroup. For a unitary representation $\pi$ of $Q$, one has
    \begin{equation*}
        \text{$\pi$ is $L$-tempered} \iff \text{$\Ind_Q^G\pi$ is $G$-tempered}.
    \end{equation*}
\end{conjecture}

When $\pi$ is trivial on $U$, this is a basic fact of classical parabolic induction, \emph{cf.}~\cite[Lem~3.6]{benoist-kobayashi2023tempered4}.
The point of \autoref{conj bk: parabolic induction} is that $U$ may act nontrivially.
In \cite{benoist-kobayashi2023tempered4}, Benoist--Kobayashi essentially proved the equivalence for certain unitary representations on $\rmL^2$-spaces, by their idea of ``domination by $G$-spaces''.
They also proved the implication $\Leftarrow$ in general and the implication $\Rightarrow$ in the cases $G=\SL_n(\bbR)$, $\SL_n(\bbC)$, or low-dimensional symplectic groups.
Their unpublished proof involves successively applying Mackey analysis to an irreducible unitary representation of $Q$ and eventually reducing to tempered homogeneous spaces of $G$, which was communicated to the author by Y.~Benoist.

In this work, we approach \autoref{conj bk: parabolic induction} from two directions.
\begin{itemize}
    \item If $\pi$ is $L$-tempered, \autoref{thm chh} gives a pointwise decay estimate for coefficients of $\pi$ on $L$. Does the same estimate hold for $lu$, uniformly in $u\in U$?
    \item If we replace $Q$ by an arbitrary algebraic subgroup $H<G$, can we characterize tempered induction from $H$ to $G$?
\end{itemize}

\subsubsection*{Setting}
We will work with the following class of groups.

\begin{definition}\label{def: almost alg lie gps}
    An \emph{almost algebraic (real) Lie group} is a triple $(G,\bfG,p^G)$, where $G$ is a real Lie group, $\bfG$ is a linear algebraic $\bbR$-group and $p^G\colon G\twoheadrightarrow G_0$ is a Lie group homomorphism with finite kernel onto an open subgroup $G_0$ of $\bfG(\bbR)$.
    We will often refer only to $G$, leaving $\bfG$, $G_0$ and $p^G$ implicit.

    We say that $G$ is reductive or semisimple if $\bfG$ is so.
    The topology on $G$ is understood to be the analytic topology.
    A closed subgroup $H<G$ is said to be \emph{semialgebraic} if it is open in $(p^G)^{-1}(\bfH(\bbR)\cap G_0)$, where $\bfH$ is the Zariski closure of $p^G(H)$ in $\bfG$.
    In this case, $H$ inherits the almost algebraic structure $(H,\bfH,p^G|_H)$.
\end{definition}

An almost algebraic structure determines a canonical structure of an almost linear Nash group (Nash = real-analytic semialgebraic); conversely, every almost linear Nash group arises this way, \emph{cf.}~\cite[\S3.1]{liu-sun2013uniqueness}, \cite{sun2015almost}.
Under this identification, semialgebraic subgroups and Nash subgroups coincide.
We say two almost algebraic Lie groups are isomorphic (write $\cong$) if their underlying Nash Lie groups are Nash isomorphic.

Unless otherwise stated, we denote the Lie algebra of a Lie group by the corresponding Fraktur letter.
The following notation will be convenient.

\begin{notation*}
    Given two nonnegative functions $f_1,f_2$ on the same space, we write $f_1\ll f_2$ or $f_2\gg f_1$ if $f_1\leq Cf_2$ for some constant $C>0$.
    We write $f_1\asymp f_2$ if both $f_1\ll f_2$ and $f_1\gg f_2$ hold.
    We use subscripts in $\ll_{\bullet},\gg_{\bullet},\asymp_{\bullet}$ to indicate the dependence of the comparison constants.
\end{notation*}

\subsection{A Levi-domination principle}

\begin{theorem}[Levi-domination principle]\label{mythm: levi-domination principle}
    Let $G=LU$ be an almost algebraic Lie group with its Levi decomposition and fix a Cartan decomposition $L=K A K$.
    Then any $L$-tempered unitary representation $(\pi,\scrV)$ of $G$ is \emph{$\Xi_0$-dominated}: for all $K$-finite vectors $\bfv,\bfw\in\scrV$ and all $l\in L$, $u\in U$, one has
    \begin{equation*}
        \modinn{\pi(lu)\bfv,\bfw} \leq \sqrt{\dim\langle{\pi(K)\bfv}\rangle \dim\langle{\pi(K)\bfw}\rangle} \Norm{\bfv}\Norm{\bfw} \Xi_0^L(l),
    \end{equation*}
    where $\Xi_0^L$ is the Harish-Chandra spherical function of $(L,K)$.
\end{theorem}

Applying \autoref{thm chh} to $\pi|_L$, one obtains the converse.
If $\pi$ is $G$-tempered, the same estimate follows from Herz's \emph{principe de majoration} \cite{herz1970sur-le-phenomene}.
However, $L$-temperedness is in general stronger than $G$-temperedness, as we illustrate in \autoref{subsec: example non-tempered}.

\autoref{thm chh} applied to $\pi|_L$ gives $\modinn{\pi(l)\bfv,\bfw}\leq C_{\bfv,\bfw} \Xi_0^L(l)$ for $l\in L$ and all $K$-finite vectors $\bfv,\bfw\in\scrV$.
But to estimate $\modinn{\pi(lu)\bfv,\bfw}$, one cannot simply replace $\bfv$ by $\pi(u)\bfv$, since the latter need not be $K$-finite or have uniformly bounded Sobolev norms.
The Levi-domination principle yields nevertheless $\sup_{u\in U} \modinn{\pi(lu)\bfv,\bfw}\leq C_{\bfv,\bfw}\Xi_0^L(l)$ with the same sharp factor.
In a related direction, Wang \cite{wang2014uniform} obtained uniform decay along the semisimple factor for unitary representations of certain semidirect products.

Applying Levi-domination to parabolic subgroups yields the first corollary.

\begin{corollary}[see \autoref{lem: BK G to Q} and \autoref{lem: LTD implies BK Q to G}]
    \autoref{conj bk: parabolic induction} holds.
\end{corollary}

In \autoref{thm: tempered decay / domination by Xi, equiv def}, we give equivalent formulations of $\Xi_0$-domination in terms of pointwise decay, quadratic-mean decay, operator norms and domination by homogeneous spaces.
These generalize Cowling's formulation \cite{cowling2023decay} for semisimple Lie groups and incorporate Benoist--Kobayashi's idea of ``domination by $G$-spaces''.

Another consequence is an intrinsic characterization of Levi-temperedness. Recall that a unitary representation $\pi$ of an lcsc group $G$ is tempered iff $\opnorm{\pi(f)}\leq \opnorm{\lambda_G(f)}$ for all $f\in \Cc(G)$.
It turns out that restricting this inequality to nonnegative functions characterizes Levi-temperedness.
In particular, Levi-temperedness depends only on the underlying lcsc group rather than the almost algebraic structure of $G$.

\begin{corollary}[see \autoref{thm: tempered decay / domination by Xi, equiv def}]
    Let $G$ be an almost algebraic Lie group. A unitary representation $\pi$ of $G$ is Levi-tempered iff $\opnorm{\pi(f)} \leq \opnorm{\lambda_G(f)}$ for all $f\in\Cc(G)_{\geq 0}$.
\end{corollary}

\subsection{Characterization of tempered induction}
Our next result characterizes the temperedness of a unitary induction to a real reductive group from an arbitrary semialgebraic subgroup, in terms of the exponential decay rate and integrability of matrix coefficients on the Levi factor. 

For the real reductive group $S$ below, we fix a Cartan decomposition $S=K_S A_S K_S$ and a Cartan projection $\kappa_S\colon S\to \alie_S/\wt W_S$, where $\wt W_S\coloneq N_{K_S}(A_S)/Z_{K_S}(A_S)$.

\begin{theorem}[Tempered induction to reductive groups]\label{mythm: tempered induction to reductive}
    Let $G$ be a real reductive group and let $H=SW$ be a semialgebraic subgroup with its Levi decomposition.
    For a unitary representation $(\pi, \scrV)$ of $H$, TFAE.
    \begin{enumerate}
        \item{[tempered induction]} The unitary induction $\Ind_H^G \pi$ is $G$-tempered.
        \item{[uniform decay on Levi]} For every $H$-smooth vector $\bfv\in\scrV^\infty$, every $\varepsilon>0$ and all $s\in S$, one has
        \begin{equation*}
            \modinn{\pi(s) \bfv, \bfv} \ll_{\bfv,\varepsilon} \bigexp{\frac{1}{2}(\varrho_{\glie/\hlie}-\varrho_{\hlie})(\kappa_S(s))+\varepsilon\norm{\kappa_S(s)}}.
        \end{equation*}
        \item{[weighted $\rmL^{2+}$ on Levi]} There is a total subset $\scrV_0\subset\scrV$ such that for all $\bfv\in\scrV_0$, one has
        \begin{equation*}
            \inn{\pi(\cdot)\bfv,\bfv}e^{-\frac{1}{2}(\varrho_{\glie/\hlie}-\varrho_{\wlie})(\kappa_S(\cdot))} \in \rmL^{2+}([S^\circ, S^\circ]).
        \end{equation*}
    \end{enumerate}
\end{theorem}

\autoref{mythm: tempered induction to reductive} unifies the following cases:
\begin{itemize}
    \item for $H=G$, this directly follows from \autoref{thm chh}, since the spherical function $\Xi_0^S$ is asymptotic to $e^{-\frac{1}{2}\varrho_\slie\kappa_S(\cdot)}$ up to polynomial factors;
    \item for $\pi=1_H$, one recovers Benoist--Kobayashi's geometric criterion \eqref{eq thm: bk criterion, G reductive};
    \item for a parabolic subgroup $H$, one obtains \autoref{conj bk: parabolic induction}, as $\varrho_{\glie/\hlie}=\varrho_\wlie$ in this case.
\end{itemize}

More generally, for nonreductive almost algebraic Lie groups, we characterize the Levi-temperedness of induced representations from semialgebraic subgroups.

\begin{theorem}[Levi-tempered induction]\label{mythm: Levi-tempered algebraic induction}
    Let $G=LU$ be an almost algebraic Lie group and $H=SW$ a semialgebraic subgroup, with their respective Levi decompositions.
    For a unitary representation $(\pi, \scrV)$ of $H$, TFAE.
    \begin{enumerate}
        \item{[Levi-tempered induction]} The unitary induction $\Ind_H^G \pi$ is $L$-tempered.
        \item{[uniform decay on Levi]} For every $H$-smooth vector $\bfv\in\scrV^\infty$, every $\varepsilon>0$ and all $s\in S$, one has
        \begin{equation*}
            \modinn{\pi(s) \bfv, \bfv} \ll_{\bfv,\varepsilon} \bigexp{\frac{1}{2}(\varrho_{\glie/\hlie}+\varrho_{\ulie}-\varrho_{\hlie})(\kappa_S(s))+\varepsilon\norm{\kappa_S(s)}}.
        \end{equation*}
        \item{[weighted $\rmL^{2+}$ on Levi]} There is a total subset $\scrV_0\subset\scrV$ such that for all $\bfv\in\scrV_0$, one has
        \begin{equation*}
            \inn{\pi(\cdot)\bfv,\bfv} e^{-\frac{1}{2}(\varrho_{\glie/\hlie}+\varrho_{\ulie}-\varrho_{\wlie})(\kappa_S(\cdot))} \in \rmL^{2+}([S^\circ, S^\circ]).
        \end{equation*}
    \end{enumerate}
\end{theorem}

Setting $\pi = 1_H$ and taking $S<L$, one recovers Benoist--Kobayashi's criterion \eqref{eq thm: bk criterion, LU}, Indeed, by additivity of the spectral growth functions, we have
$$\varrho_{\glie/\hlie}+\varrho_{\ulie}-\varrho_{\hlie} = 2\varrho_{\glie/\hlie}-\varrho_{\llie}$$ on $\slie$.
The extension to Hilbert bundle valued case \cite[Thm~3.3]{benoist-kobayashi2023tempered4} can also be recovered by specializing $\pi$ to be the corresponding Koopman representations.

\subsection{Proof strategy and paper organization}
The proof of the Levi-domination principle relies on two main ingredients: an oscillatory domination principle and a characterization of tempered reductive induction. These are combined through Mackey analysis and an induction argument on the dimension of the Levi factor. 
The resulting Levi-domination principle settles the Benoist--Kobayashi conjecture, which in turn allows us to reduce the general characterization of Levi-tempered induction to the reductive case.

After collecting preliminaries and notation in \autoref{sec: pre}, we establish in \autoref{sec: ind rep} two formulas which allow us to control the matrix coefficients of an induced representation from the inducing one (ascending) and \emph{vice versa} (descending), extending the approach of the author's joint work \cite{benoist-liang2025on-the-rate} with Benoist.
In \autoref{sec: sph dom}, we combine Cowling's approach \cite{cowling2023decay} with Benoist--Kobayashi's notion of domination by $G$-spaces \cite{benoist-kobayashi2022tempered2,benoist-kobayashi2023tempered4} to obtain several equivalent characterizations of spherical domination for unitary representations of general lcsc groups with an Iwasawa decomposition.
\autoref{sec: LTD BK} introduces the Levi-tempered domination (LTD) property, proves the descending implication of the Benoist--Kobayashi (BK) conjecture, and reduces the ascending direction to LTD.

In \autoref{sec: red ind}, we characterize tempered reductive induction (\autoref{thm: tempered reductive induction}).
For the descending direction, a key geometric ingredient is to construct equivariant local Nash sections by the analytic Luna slice theorem.
In \autoref{sec: osc dom pple}, we establish an oscillatory domination principle (\autoref{thm: domination osc rep, general LU}), by eventually reducing to the oscillator representations through an induction argument on the dimension of the unipotent radical, inspired by Angelopoulos \cite{angelopoulos1973on-unitary}.

In \autoref{sec: LTD}, we incorporate these ingredients into Mackey analysis to prove LTD (\autoref{mythm: levi-domination principle}) and thereby completes the proof of BK, followed by the discussion of a Levi-tempered representation that is not tempered.
Finally, in \autoref{sec: levi-tempered}, we apply these results to obtain the full characterization of Levi-tempered induction (\autoref{mythm: Levi-tempered algebraic induction}).

\subsection*{Acknowledgements}
This work could not have taken shape without the constant guidance and encouragement of my advisor, Yves Benoist. 
I am deeply grateful to him for sharing his earlier work on the Benoist--Kobayashi conjecture, particularly his proof for the $\SL$-family, and for the many inspiring discussions throughout the development of this work.
I also thank him for his careful reading of an earlier draft and his helpful feedbacks.

This work is supported by the Jean-Pierre Aguilar doctoral scholarship from the Fondation CFM pour la Recherche.
    \section{Preliminaries and notation}\label{sec: pre}

\subsection{Integration on groups}
On a locally compact second countable (lcsc) group $G$, we denote by $\dif g$ the left Haar measure unless otherwise stated.
The convolution of functions on $G$ is defined by
\begin{equation*}
    f_1* f_2(x) = \int_G f_1(y) f_2(y^{-1}x) \dif y.
\end{equation*}
The *-operation is given by $f^*(x) = \overline{f(x^{-1})} \Delta_G(x^{-1})$,
where $\Delta_G$ is the modular function on $G$ with the convention $\dif(xg)=\Delta_G(g)\dif x$, so that $\dif(x^{-1}) = \Delta_G(x^{-1}) \dif x$ defines a right Haar measure on $G$.
These operations make $\Cc(G)$ a convolution *-algebra.

\subsubsection*{Integration on homogeneous spaces}
Let $H<G$ be a closed subgroup.
We fix a density function (called ``rho-function'' in textbooks like \cite{folland2016a-course,kaniuth-taylor2013induced}, but we will refrain from this term) for the pair $(G,H)$, which is a positive continuous function $\delta\colon G\to \bbR^+$ with
\begin{equation*}
    \delta(gh) = \delta(g) \frac{\Delta_H(h)}{\Delta_G(h)}, \qquad \text{for all $g\in G,\, h\in H$.}
\end{equation*}
It defines a quasi-invariant Radon measure on $G/H$ by
\begin{equation}\label{eq ppty: int on G/H}
    \int_{G/H} \int_{H} \phi(xh)\dif h \dif(xH) = \int_{G} \phi(x)\delta(x) \dif x,
\end{equation}
for all test functions $\phi\in\Cc(G)$.
When $G,H$ are Lie groups, we will choose $\dif(xH)$ to be a smooth density so that the Radon--Nikodym derivatives are smooth.

\subsection{Unitary representations}
A unitary representation $(\pi,\scrV)$ of an lcsc group $G$ consists of a group homomorphism $\pi\colon G\to \rmU(\scrV)$ to the group of unitary operators on a complex Hilbert space $\scrV$, which is continuous with respect to the strong operator topology, \emph{cf.}~\cite{bekka-harpe2008kazhdans,folland2016a-course}.
A \emph{matrix coefficient} of $\pi$ is a function on $G$ of the form $g\mapsto \inn{\pi(g)\bfv,\bfw}$ with $\bfv,\bfw\in\scrV$. Our convention for the Hilbert inner product is $\inn{\alpha\bfv,\beta\bfw} = \alpha\overline{\beta}\inn{\bfv,\bfw}$.

Two unitary representations $(\pi_1,\scrV_1)$ and $(\pi_2,\scrV_2)$ are \emph{(unitarily) equivalent} (denoted by $\pi_1\cong \pi_2$) if there
exists a $G$-intertwining unitary isomorphism between $\scrV_1$ and $\scrV_2$, in which case $\pi_1,\pi_2$
share the same collection of matrix coefficients.
We will not distinguish unitarily equivalent representations. The unitary dual $\wh{G}$ is the set of equivalence classes of irreducible unitary representations of $G$. 

\subsubsection*{Integrated representations}
For a unitary representation $(\pi,\scrV)$ of $G$ and $f\in \Cc(G)$, we define
\begin{equation*}
    \pi(f) \coloneq \int_G f(x)\pi(x) \dif x \in \calL(\scrH).
\end{equation*}
Then $\pi\colon \Cc(G) \to \calL(\scrH)$ defines a morphism of *-algebras with $\pi(f_1 * f_2) = \pi(f_1) \pi(f_2)$ and $\pi(f)^* = \pi(f^*)$.

\subsubsection*{Smooth vectors}
When $G$ is a (real) Lie group, a vector $\bfv\in\scrV$ is said to be \emph{smooth} (or \emph{$G$-smooth} to specify $G$), if the orbital map $g\mapsto \pi(g)\bfv$ is a smooth vector-valued function on $G$. Equivalently, given any differential operator $D$ at the identity $e\in G$, one has $\pi(D)\bfv\coloneq D(\pi(\cdot)\bfv)|_{e} \in \scrV$, \emph{cf.}~\cite[\S III.3]{knapp1986representation}.

\subsubsection*{Induced representations}
The notation $\Ind_H^G$ always refers to normalized unitary induction.
There are different models to realize the induction, but they all produce unitarily equivalent representations on $G$, \emph{cf.}~\cite[\S6.1]{folland2016a-course} or \cite[\S2.4]{kaniuth-taylor2013induced}. We will recall one construction in \autoref{sec: ind rep}.

One gets from $\Ind_H^G 1_H$ the quasi-regular representation $(\lambda_{G/H}, \rmL^2(G/H))$.
More generally, given a measure-class-preserving measurable action of $G$ on a $\sigma$-finite measure space $(X,\mu)$, the associated \emph{Koopman representation} $(\lambda_{X},\rmL^2(X,\mu))$ is defined by
\begin{equation*}
    \lambda_{X}(g)f(x) = f(g^{-1}.x) \left(\frac{\drm(g_*\mu)}{\drm\mu}(x)\right)^{\frac{1}{2}}, \qquad \text{for $f\in\rmL^2(X,\mu), \,x\in X$,}
\end{equation*}
is a unitary representation of $G$, \emph{cf.}~\cite[\S A.6]{bekka-harpe2008kazhdans}. Up to unitary equivalence, the Koopman representation depends only on the measure class of $\mu$.
By specializing $X$ to be a homogeneous space $G/H$, one recovers the quasi-regular representation $\lambda_{G/H}$.

\emph{Induction in stages} \cite[Thm~2.47, p.~96]{kaniuth-taylor2013induced}: for closed subgroups $F<H<G$ and any unitary representation $\pi$ of $F$, one has $\Ind_H^G\Ind_F^H\pi \cong \Ind_F^G\pi$.

\emph{Inner tensor product formula} \cite[Thm~2.58, p.~106]{kaniuth-taylor2013induced}: let $H<G$ be a closed subgroup, $\pi$ be a unitary representation of $G$ and $\sigma$ be a unitary representation of $H$. Then
\begin{equation}\label{eq lem: inner tensor product formula}
    \Ind_H^G(\pi|_H\otimes \sigma) \cong \pi \otimes \Ind_{H}^G\sigma.
\end{equation}
In particular, taking $\sigma=1_H$ yields $\Ind_H^G(\pi|_H)\cong \pi\otimes \lambda_{G/H}$.

\emph{Fell's absorption principle.} By setting $H=1$ and $\sigma=1_H$ in \eqref{eq lem: inner tensor product formula}, we deduce that the tensor $\pi\otimes \lambda_G$ is always equivalent to a multiple of $\lambda_G$.

For semidirect products, we record two easily derived formulas. If $H\ltimes U$ is a closed subgroup in $G\ltimes U$, then $(\Ind_{HU}^{GU}\pi)|_{G}\cong \Ind_H^G\pi$ for any unitary representation $\pi$ of $H$.
If $G\ltimes V$ is a closed subgroup in $G\ltimes U$, then $(\Ind_{GV}^{GU}\pi)|_{G} \cong \pi|_G \otimes \lambda_{U/V}$ for any unitary representation $\pi$ of $GU$, where $\lambda_{U/V}$ is the Koopman representation associated with the adjoint $G$-action on $U/V$.

\subsubsection*{Weak containment}
For more details, see \cite[App.~F]{bekka-harpe2008kazhdans}, \cite[Ch~3]{folland2016a-course}, \cite[Ch~1--2]{kaniuth-taylor2013induced}.
Given two unitary representations $\pi, \sigma$ of an lcsc group $G$, we say that $\pi$ is \emph{weakly contained} in $\sigma$ and write $\pi\prec\sigma$, if every diagonal matrix coefficient of $\pi$ can be approximated uniformly on compacta by finite sums of diagonal matrix coefficients of $\sigma$.
If $\pi\prec\sigma$ and $\sigma\prec\pi$, we say that $\pi,\sigma$ are \emph{weakly equivalent} and write $\pi\approx\sigma$. Weak containment does not distinguish multiplicity: one has $\pi\approx n\pi$ for any $n\in \bbN^*\cup\setdef{\infty}$.

If $\pi$ is irreducible and $\pi\prec\sigma$, then any diagonal matrix coefficient of $\pi$ can be directly approximated by diagonal matrix coefficients of $\sigma$, uniformly on compacta.

A basic fact is that $\pi\prec \sigma$ iff $\opnorm{\pi(f)} \leq \opnorm{\sigma(f)}$ for all $f\in \Cc(G)$.

Using weak containment, one can define the \emph{Fell topology} on the unitary dual $\wh{G}$.
The \emph{support} $\supp\pi$ of a unitary representation $\pi$ is the set of $[\sigma]\in\wh{G}$ with $\sigma\prec \pi$, which is always a closed subset of $\wh{G}$.

Weak containment is preserved by restriction, induction and tensoring. Sometimes one also says that these operations are continuous (for the Fell topology).

A \emph{tempered representation} of $G$ is a unitary representation $\pi$ of $G$ with $\pi\prec\lambda_G$.

An lcsc group $G$ is amenable iff $1_G\prec \lambda_G$.

\subsection{Almost algebraic Lie groups}\label{subsec: almost alg lie gps}
References include \cite{bourbaki1989lie-groups1to3,bourbaki2005lie-groups7to9} for generalities on Lie groups and Lie algebras, and \cite{sun2015almost,fang-sun2016chevalleys} for almost linear Nash groups.

Our \autoref{def: almost alg lie gps} of reductive almost algebraic Lie groups coincide with real reductive groups in the sense of Wallach \cite[\S2.1, p.~42]{wallach1988real} and Vogan \cite[Def~4.6]{vogan2008unitary}.
We may thus refer to them simply as real reductive groups. 
Likewise, the underlying Lie groups of real semisimple groups are precisely the semisimple Lie groups with finitely many connected components whose identity component has finite center (\cite[Thm~1.5]{sun2015almost}).

An almost algebraic Lie group $U$ is said to be \emph{unipotent}, if $\bfU$ is unipotent and $p^{U}$ is an isomorphism.
This coincides with the notion of unipotent Nash groups, \emph{cf.}~\cite[Thm~1.2]{sun2015almost}.
Every such group $U$ is simply connected, nilpotent and admits the exponential coordinate $\exp_U\colon \ulie \to U$, and every analytic subgroup of $U$ is algebraic.

Note that a real Lie group may admit different almost algebraic structures, \emph{e.g.}~$\bbR$ can be either reductive or unipotent.

\subsubsection*{Levi decomposition} 
Every algebraic $\bbR$-group admits a Levi decomposition $\bfG=\bfL\bfU\cong \bfL\ltimes \bfU$, where $\bfU$ is the unipotent radical and $\bfL$ is a maximal reductive algebraic $\bbR$-subgroup of $\bfG$, both defined over $\bbR$. The \emph{Levi factor} $\bfL$ is unique up to $\bfU$-conjugation. In particular, this implies that $G$ admits a Levi decomposition $G=LU\cong L\ltimes U$ with $U$ unipotent and $L$ reductive.

For an almost algebraic Lie group $G=L\ltimes U$, TFAE: $G$ is nonamenable $\Leftrightarrow$ $L$ is nonamenable $\Leftrightarrow$ $\frakl$ has a noncompact simple ideal $\Leftrightarrow$ $\bfL$ has an $\bbR$-isotropic almost simple factor $\Leftrightarrow$ $[\bfL^\circ,\bfL^\circ]$ has positive real rank.

\subsubsection*{Kirillov's theory}
Let $U$ be a real unipotent group. Kirillov's theorem gives an explicit homeomorphism between the space of coadjoint orbits $\ulie^*/\Ad^*(U)$ and the unitary dual $\wh{U}$. More precisely, given a (real) linear form $\ell\in\ulie^*$, a \emph{polarization} is a maximal Lie subalgebra $\vlie\subset \ulie$ satisfying $\ell([\vlie,\vlie])=0$. One obtains a (unitary) character of the analytic subgroup $V=\exp\vlie$ by $\chi_{\ell,V}(\exp Y) = e^{2\pi i \ell(Y)}$ for $Y\in\vlie$. Then one forms the induced representation $\rho_{\ell,V} = \Ind_V^U\chi_{\ell,V}$. It turns out that the equivalence class $[\rho_{\ell,\vlie}]$ depends on neither the choice of polarization $\vlie$ nor the representative $\ell$ of its coadjoint orbit, and that the map
\begin{equation*}
    \ulie^*/\Ad^*(U) \longrightarrow \wh{U}, \qquad \Ad^*(U)\ell \longmapsto [\rho_{\ell,\vlie}],
\end{equation*}
is an homeomorphism with respect to the Fell topology, \emph{cf.}~\cite[Ch~2]{corwin-greenleaf1990representations}.

\subsubsection*{Mackey analysis}
Under some regularity conditions, Mackey \cite{mackey1958unitary} developed a general machinery to study unitary representations of a locally compact group via its normal subgroup.
Using Mackey's method, Duflo \cite{duflo1982theorie} described the unitary duals of algebraic Lie groups by assuming knowledge of the reductive ones.

Let $G=L\ltimes U$ be an almost algebraic Lie group with its Levi decomposition. Given an irreducible unitary representation $(\rho,\scrV_\rho)$ of $U$, denote by
\begin{equation*}
    S\coloneq \Stab_{L}([\rho]) = \setdef{l\in L: \rho\circ \Ad(l) \cong \rho}
\end{equation*}
the $L$-stabilizer of the equivalence class $[\rho]\in\wh{U}$.
By Schur's lemma, for every $s\in S$ there exists a unitary operator $\omega(s)$, unique up to modulus-one scalar, such that 
\begin{equation*}
    \omega(s) \rho(u) \omega(s)^{-1} = \rho(sus^{-1}),\qquad u\in U.
\end{equation*}
This gives rise to a projective unitary representation
\begin{equation}\label{eq def: proj uni rep [omega]}
    [\omega]\colon SU\longrightarrow \rmU(\scrV_{\rho})/\rmU_1, \qquad su\mapsto [\omega(s)\rho(u)],
\end{equation}
which we call the \emph{projective extension} of $\rho$ to $SU$.
Choosing a measurable lift of $[\omega]$ on $S$ gives a cocycle unitary representation $\omega$ of $S$ with 2-cocycle $c_\omega$ determined by
\begin{equation}\label{eq def: cocycle c_omega}
    \omega(s_1)\omega(s_2) = c_{\omega}(s_1,s_2)\omega(s_1s_2),\qquad s_1,s_2\in S.
\end{equation}
For any cocycle unitary representation $\sigma$ of $S$ with inverse cocycle $c_{\omega}^{-1}$, the tensor product
\begin{equation}\label{eq def: tensor of cocycle rep}
    (\omega\otimes\sigma)(su) \coloneq \omega(s)\rho(u)\otimes \sigma(s)
\end{equation}
defines a genuine unitary representation of $SU$.
We will only need the following part of Mackey theory in this setting.

\begin{lemma}[{\cite[Thm~8.4]{mackey1958unitary}, \cite[Ch~II, \S12--14]{duflo1982theorie}}]\label{lem: mackey for alg lie gps}
    Let $G=L\ltimes U$ be an almost algebraic Lie group with its Levi decomposition.
    \begin{enumerate}
        \item For any $[\rho]\in\wh{U}$, the stabilizer $S\coloneq\Stab_{L}([\rho])$ is a semialgebraic subgroup of $L$.
        \item Retain the notation in \eqref{eq def: cocycle c_omega}, \eqref{eq def: tensor of cocycle rep}. For any irreducible cocycle unitary representation $\sigma$ of $S$ with cocycle $c_{\omega}^{-1}$, the unitary representation $\Pi \coloneq \Ind_{SU}^G(\omega\otimes \sigma)$ is irreducible.
        \item Conversely, every irreducible unitary representation of $G$ arises this way, for some $[\rho]\in \wh{U}$ and some irreducible cocycle unitary representation $\sigma$ of its $L$-stabilizer.
    \end{enumerate}
\end{lemma}
\begin{proof}
    Although our class of groups is slightly larger than Duflo's $C_{\bbR}$-class \cite[Ch~III.2]{duflo1982theorie}, the proof is the same as \cite[Ch~II, \S12--14]{duflo1982theorie}, since given a finite cover $p^G\colon G\to G_0$, the adjoint action of $G$ on $\glie$ always factors through $G_0$.
\end{proof}

\subsection{Real reductive groups}\label{subsec: real red gps}
General references for this part include \cite[Ch~V]{knapp1986representation} and \cite[Ch~2]{wallach1988real}.

Let $G$ be a real reductive group with $\glie$ nonabelian and let $\theta$ be a Cartan involution (of both $\glie$ and $G$) giving rise to the $\pm 1$-eigenspace decomposition $\glie = \klie \oplus \plie$. 
The set of fixed points $K\coloneq G^{\theta}$ is a maximal compact and semialgebraic subgroup of $G$ with $\Lie(K)=\klie$ and meets every connected component of $G$, \emph{i.e.} $G=KG^\circ$. The polar decomposition states that the multiplication $K\times \exp\plie\to G$ is a diffeomorphism.

The linear structure of $\bfG$ gives rise to a trace form $B_0$ on $\glie$ which is nondegenerate and $\Ad(G)$-invariant. The Cartan involution yields an $\Ad(K)$-invariant inner product $B_{\theta}(X,Y) \coloneq -B_0(X,\theta Y)$ on $\glie$.

A maximal abelian subalgebra $\alie$ contained in $\plie$ is a \emph{Cartan subspace}. Its adjoint action on $\glie$ is real semisimple and jointly diagonalizable, giving the root space decomposition
\begin{equation*}
    \glie = \mlie_0 \oplus \alie \oplus \bigoplus_{\alpha\in \Sigma} \glie_{\alpha},
\end{equation*}
where $\mlie_0\coloneq Z_{\klie}(\alie)$ and $\Sigma$ is the set of (nonzero) restricted roots. 
The connected components of $\alie-\cup_{\alpha\in\Sigma}\ker \alpha$ are the \emph{open Weyl chambers}.
The (restricted) Weyl group $W_G=W(\glie,\alie)$ is defined to be the finite quotient group $N_{K^\circ}(\alie)/Z_{K^\circ}(\alie)$. It acts simply transitively on the set of Weyl chambers.

By fixing a (closed) Weyl chamber $\alie^+$, we fix a positive system $\Sigma^+\subset \Sigma$ with $\Sigma = \Sigma^+ \sqcup -\Sigma^+$.
Define $m_{\alpha} \coloneq \dim\glie_{\alpha}$ and $\rho_G \coloneq \frac{1}{2} \sum_{\alpha\in \Sigma^+} m_{\alpha} \alpha$.
The linear form $\rho_G$ is related to the spectral growth function $\varrho_{\glie}$ via $\varrho_{\glie} = 2\rho_G$ on $\alie^+$, \emph{cf.}~\cite[\S4.2]{benoist-liang2025on-the-rate}.

Subtleties arise as we allow disconnected $\bfG$. We define $\wt W_G$ to be the finite quotient group $N_K(\alie)/Z_K(\alie)$.
It contains $W_G$ as a normal subgroup. If $G$ is of inner type (\emph{e.g.}~if $\bfG$ is Zariski connected), then $W_G= \wt W_G$, \emph{cf.}~\cite[2.2.10, pp.~52--54]{wallach1988real}, but in general they differ.
Writing $\Omega_G\coloneq \Stab_{\wt W_G}(\alie^+)$, then
\begin{equation*}
    \wt W_G = W_G \rtimes \Omega_G.
\end{equation*}
We restate more explicitly the relationship between $\varrho_\glie$ and $\rho_G$: for all $X\in \alie$,
\begin{equation}\label{eq ppty: varrho_g and rho_G}
    \varrho_{\glie}(X) = \max_{w\in W_G} 2\rho_G(wX) = \max_{w\in \wt W_G} 2\rho_G(wX) = 2\rho_{G}(\wt W_G.X\cap \alie^+).
\end{equation}


\subsubsection*{Cartan decomposition}
Generalizing the singular value decomposition of matrices, we have the Cartan decomposition $G= KA K$, where $A=\exp \alie$.
If $G$ is not of inner type, then one should not identify $K\backslash G / K$ with $\alie^+$ but instead with $\alie/\wt W_G = \alie^+/\Omega_G$, \emph{cf.}~\cite[\S2C--2D]{iozzi-morris2004tessellations}. We thus define the \emph{Cartan projection} by
\begin{equation*}
    \kappa=\kappa_G \colon G\longrightarrow \alie/\wt W_G, \qquad g\in K\exp\kappa(g) K.
\end{equation*}
The adjoint-invariant inner product $B_\theta$ restricts to a $\wt W_G$-invariant Euclidean norm $\norm{\cdot}$ on $\alie$.
The Cartan projection behaves uniformly under compact perturbations.
\begin{lemma}[{\cite[Prop~5.1]{benoist1996actions}}]\label{lem: cartan proj BgB}
    Given any compactum $B\Subset G$, there exists a positive constant $r=r(B)$ such that $\kappa(BgB)$ is always contained in the closed $r$-neighborhood $\alie(\kappa(g), r)$ of $\kappa(g)$ modulo $\wt W_G$.\qed
\end{lemma}

The Cartan decomposition also comes with a useful integration formula.

\begin{lemma}[{\cite[2.4.2, p.~61]{wallach1988real}}]\label{lem: integral KAK}
    Normalizing the Haar measures, one has for all $f\in\rmL^1(G)$
    \begin{equation*}
        \int_G f(g) \dif g = \iiint_{K\times \alie \times K} f(k_1 \exp(X) k_2) \prod_{\alpha\in\Sigma^+} \norm{\sinh\alpha(X)}^{m_{\alpha}} \dif k_1 \dif X \dif k_2.
    \end{equation*}
    As a consequence, if $f$ is a nonnegative measurable function on $G$, then
    \begin{equation*}
        \int_G f(g) \dif g \ll_{G} \iiint_{K\times \alie \times K} f(k_1 \exp(X) k_2) \,e^{\varrho_{\glie}(X)} \dif k_1 \dif X \dif k_2.\qedineq
    \end{equation*}
\end{lemma}

\subsubsection*{Parabolic subgroups}
Following the more flexible definition in Vogan \cite[Def~5.1]{vogan2008unitary}, we define a \emph{parabolic subgroup} to be a closed subgroup $Q<G$ whose complexified Lie algebra $\qlie(\bbC)$ is a parabolic subalgebra of $\glie(\bbC)$.
Such a subgroup $Q$ has finite index in the \emph{full} parabolic subgroup $N_G(\qlie)$ and is therefore semialgebraic.

Let $\nlie_Q$ be the unipotent radical of the parabolic subalgebra $\qlie$ and let $N_Q$ be the associated analytic subgroup. Then $N_G(\qlie) = N_G(\nlie_Q)$.
The positive Weyl chamber $\alie^+$ determines the nilpotent subalgebra $\nlie_0\coloneq \sum_{\alpha\in\Sigma^+} \glie_{\alpha}$ and the minimal parabolic subalgebra $\frakp_0\coloneq N_{\glie}(\nlie_0)=\mlie_0\oplus\alie\oplus\nlie_0$.
We call $P_0\coloneq N_G(\nlie_0)^{\circ}$ the minimal parabolic subgroup.
The full minimal parabolic subgroup $N_G(\nlie_0)$ is a maximal amenable subgroup of $G$.

Equivalently, a parabolic subgroup $Q<G$ is a closed subgroup which contains a conjugate of $P_0$.
Up to conjugation by $K^{\circ}$, one can assume $P_0<Q$ and hence $AN_0<Q$. Iwasawa decomposition then gives $G=KAN_0=KQ$.

The Cartan involution $\theta$ determines a reductive algebraic Levi factor $L_Q\coloneq Q\cap \theta Q$ and a  Levi decomposition $Q=L_Q\ltimes N_Q$, \emph{cf.}~\cite[Prop~5.3]{vogan2008unitary}.
The unipotent radical $\Nbar_Q \coloneq \theta N_Q$ is opposite to $N_Q$. We have the following topological consequence of $\glie=\overline \nlie_Q \oplus \qlie$.
\begin{lemma}\label{lem: open cell ass w parabolic}
    For a parabolic subgroup $Q<G$, the multiplication map $\Nbar_Q \times L_Q\times N_Q \to G$ is a diffeomorphism onto an open submanifold of $G$.\qed
\end{lemma}

\subsubsection*{The Harish-Chandra spherical function}
The homogeneous $G/P_0 = K/(K\cap P_0)$ is compact and equipped with the (unique) $K$-invariant probability measure.
The Harish-Chandra spherical function associated with $(G,K)$ equals the diagonal matrix coefficient of the quasi-regular representation $\lambda_{G/P_0}$ for the $K$-invariant vector $\indicator_{G/P_0}$:
\begin{equation*}
    \Xi^G_0(g) = \inn{\lambda_{G/P_0}(g)\indicator_{G/P_0}, \indicator_{G/P_0}}, \qquad \text{for $g\in G$.}
\end{equation*}
The function $\Xi_0^G$ is positive, analytic, $KZ(G)$-bi-invariant and admits the following uniform estimates (\emph{cf.}~\cite[\S VII.8, pp.~185--191]{knapp1986representation} and \cite[Exer~IV.B.1, p.~483]{helgason2000groups}):
\begin{equation*}
    e^{-\frac{1}{2}\varrho_{\glie}\kappa(g)} \leq \Xi^G_0(g) \ll (1+\norm{\kappa(g)})^d e^{-\frac{1}{2}\varrho_{\glie}\kappa(g)},\qquad \text{for all $g\in G$,}
\end{equation*}
where the constant $d$ depends only on $G$. 
The following consequence will be useful:
\begin{equation}\label{eq ppty: harish-chandra sph fct est}
    e^{-\frac{1}{2}\varrho_{\glie}\kappa(g)} \ll \Xi^G_0(g) \ll_{\varepsilon}  e^{-\frac{1-\varepsilon}{2}\varrho_{\glie}\kappa(g)},\qquad \text{for all $g\in G, \, \varepsilon>0$.}
\end{equation}

\begin{remark}\label{rem: replace P0 by a finite-ind subgp}
    (1) If one replaces $P_0$ by either a conjugate of $P_0$ or a finite-index overgroup (\emph{e.g.}~$N_G(\nlie_0)$), then the construction above yields the same function $\Xi_0^G$.

    (2) When $G$ is amenable, it is understood that $\Xi_0^G\equiv 1$.
\end{remark}

\subsubsection*{Semisimple part}
The \emph{semisimple part} of a real reductive group $G$ is the derived subgroup $[G^\circ, G^\circ]$ of its identity component. It is a semialgebraic subgroup of $G$ and a connected semisimple Lie group with finite center (possibly trivial).

In studying temperedness, it is often convenient to pass from $G$ to its semisimple part.
Since $G/[G^\circ,G^\circ]$ is virtually abelian, a unitary representation of $G$ is $G$-tempered iff it is $[G^\circ,G^\circ]$-tempered.
The latter condition is often easier to verify: the Harish-Chandra spherical functions of $G$ and of $[G^\circ, G^\circ]$ coincide on $[G^\circ,G^\circ]$, and the $KAK$-integral formula (\autoref{lem: integral KAK}) implies $\Xi_0^G|_{[G^\circ,G^\circ]}\in \rmL^{2+}([G^\circ, G^\circ])$.

\subsection{Tempered homogeneous spaces and spectral growth functions}
Let $G$ be an lcsc group and $H<G$ be a closed subgroup. Following Benoist--Kobayashi, we say that the homogeneous space $G/H$ is \emph{tempered}, if the quasi-regular representation $\lambda_{G/H}$ is $G$-tempered.
The following observations are immediate:
\begin{itemize}
    \item If $H<G$ with $H$ amenable, then $G/H$ is tempered.
    \item If $F<H<G$ with $H/F$ tempered, then $G/F$ is also tempered.
    \item If $H\ltimes U<G\ltimes U$ with $G/H$ tempered, then $GU/HU$ is also tempered.
\end{itemize}

If $G$ is a real reductive group with $G/H$ tempered and $F<H<G$, then $G/F$ is also tempered.
In fact in this case, any unitary $G$-representation which is induced from $H$ is $G$-tempered, by Herz's \emph{principe de majoration} \cite{herz1970sur-le-phenomene}.
As recalled in \autoref{subsec: background}, Benoist--Kobayashi gave a geometric criterion for the temperedness of $G/H$ in terms of the spectral growth function $\varrho_{\bullet}$ (\autoref{def: spectral growth function}). 

To avoid confusion with other ``rho-functions'', we will exclusively use $\varrho_{\bullet}$ for this class of functions.
We record a few basic properties.
\begin{itemize}
    \item $\varrho_V$ is homogeneous: $\varrho_V(-X) = \varrho_V(X)$, $\varrho_V(tX) = \norm{t}\varrho_V(X)$ for all $t\in\bbR$.
    \item On a $\bbR$-split abelian subalgebra, $\varrho_V$ is continuous, piecewise linear and uniformly Lipschitz;
    \item Given any short exact sequence $0\to V_1\to V\to V_2\to 0$ of rational modules of some Lie algebra, one has $\varrho_V = \varrho_{V_1}+\varrho_{V_2}$.
    \item Given a rational representation $\bfG(\bbR)\to \GL(V)$ of a reductive algebraic $\bbR$-group $\bfG$, the function $\varrho_V$ on a Cartan subspace $\alie$ of $\glie$ is invariant under the group $\wt W_{\bfG(\bbR)}$; the same holds in particular for adjoint representations of reductive almost algebraic Lie groups. Thus we can compose the Cartan projection $\kappa$ with $\varrho_V$ without ambiguity.
\end{itemize}

The geometric content of the spectral growth function lies in the following lemma.

\begin{lemma}[{\cite[Lem 2.8]{benoist-kobayashi2022tempered2}}]\label{lem: rho fun and volume decay}
    Let $\bfG$ be a reductive algebraic $\bbR$-group and $G\coloneq\bfG(\bbR)\to \GL(V)$ be a rational representation on a real vector space $V$.
    Denote by $(\lambda_V, \rmL^2(V))$ the associated Koopman representation of $G$.
    Fix a Cartan projection $\kappa\colon G\to \alie/\wt W_G$.
    Then for any compact unit neighborhood $B$ in $V$, one has uniformly
    \begin{equation*}
        \Innerprod{\lambda_V(g)\indicator_{B}, \indicator_{B}} \asymp_{B} e^{-\varrho_V\kappa(g)},\qquad \text{for $g\in G$.}\qedineq
    \end{equation*}
\end{lemma}

    \section{Matrix coefficients of induced representations}\label{sec: ind rep}
In our approach, the matrix coefficients play a crucial role. In this section, we investigate different forms of matrix coefficients of induced unitary representations.

Let $G$ be an lcsc group and $H<G$ be a closed subgroup.
Write $p_{G/H}\colon G\to G/H$ and fix a density function $\delta$ and hence a quasi-invariant measure on $G/H$ as in \eqref{eq ppty: int on G/H}.

Let $(\pi,\scrV)$ be a unitary representation of $H$. We recall the following construction of the induced unitary representation $(\Pi,\scrH)\coloneq \Ind_H^G(\pi,\scrV)$: define $\scrH_0$ to be
\begin{equation*}
    \setdef{\bff\in C(G; \scrV): \text{$p_{G/H}(\supp \bff)$ is compact and $\bff(xh) = \pi(h)^{-1}\!.\bff(x)$ for $x\in G,\,h\in H$}},
\end{equation*}
and define $\scrH$ to be the completion of $\scrH_0$ under the scalar product
\begin{equation*}
    \inn{\bff_1, \bff_2} = \int_{G/H} \inn{\bff_1(x), \bff_2(x)} \dif(xH),
\end{equation*}
which is well defined since $\pi(H)$ act unitarily. The induced unitary action of $G$ is
\begin{equation*}
    \Pi(g)\bff(x) = \bff(g^{-1}x) \left(\frac{\drm(g^{-1}xH)}{\drm(xH)}\right)^{\frac{1}{2}} = \bff(g^{-1}x) \left(\frac{\delta(g^{-1}x)}{\delta(x)}\right)^{\frac{1}{2}}, \qquad x\in G.
\end{equation*}

\subsection{An integral formula (ascending)}\label{subsec: integral form of induced rep}
The first formula will allow us to control an induced representation from the coefficients of the inducing one.
We recall some ingredients from \cite{benoist-liang2025on-the-rate} by Benoist and the author.
Given $\phi\in\Cc(G)$ and $\bfv\in\scrV$, we define
\begin{equation*}
    \rmI_H^G(\phi,\bfv)(x)=\rmI(\phi,\bfv)(x) \coloneq \int_{H} \phi(xh)\pi(h)\bfv \dif h, \qquad \text{for $x\in G$.}
\end{equation*}
Then $\rmI(\phi,\bfv)\in C(G; \scrV)$ has compact support modulo $H$ and satisfies the equivariance $\rmI(\phi,\bfv)(xh) = \pi(h)^{-1}.\rmI(\phi,\bfv)(x)$ for all $x\in G$, $h\in H$. Thus it defines a vector in $\scrH$.
Recall that a subset of a topological vector space is \emph{total} if it spans a dense subspace.

\begin{lemma}[{\cite[\S6.1]{folland2016a-course}}]\label{lem: totality of I vec, int form, induced rep}
    If $\scrV^0\subset\scrV$ is a total subset, then $\setdef{\rmI(\phi, \bfv): \phi\in\Cc(G),\, \bfv\in \scrV^0}$ is total in $\scrH$.\qed
\end{lemma}

Arguing as in \cite[\S 5.1]{benoist-liang2025on-the-rate}, we have the following result.
\begin{lemma}\label{lem: integral form, induced rep}
    For $\phi_1,\phi_2\in\Cc(G)$ and $\bfv_1,\bfv_2\in\scrV$, set $\bff_i\coloneq \rmI(\phi_i,\bfv_i)\in\scrH$ for $i=1,2$. Then
    \begin{align*}
        \inn{\Pi(g)\bff_1,\bff_2}= \iint_{\substack{x\in G\\ h\in H}} \inn{\pi(h)\bfv_1, \bfv_2}\phi'_1(g^{-1}x)\overline{\phi'_2(xh^{-1})} \left(\Delta_G(h)\Delta_H(h)\right)^{-\frac{1}{2}}\dif h \dif x,
    \end{align*}
    where $\phi'_i\coloneq \phi_i \delta^{1/2}$ for $i=1,2$.\qed
\end{lemma}

For the integral in $x$, we have the following local estimate; see also \cite[Lem~4.7]{lutsko-weich2026polyhedral}.
\begin{lemma}\label{lem: integral decay for compacta}
    Let $G$ be a real reductive group. Given any $\phi_1,\phi_2\in\Cc(G)$, there exists a compactum $B=B(\phi_1,\phi_2)\Subset G$ such that the following holds uniformly for $g,h\in G$:
    \begin{equation*}
        \norm{\int_{G} \phi_1(g^{-1}x)\phi_2(xh^{-1})\dif x} \ll_{\phi_1,\phi_2} \indicator_{BgB}(h) e^{-\varrho_\glie\kappa(g)}.
    \end{equation*}
\end{lemma}
\begin{proof}
    This is proven in {\cite[Lem 5.1]{benoist-liang2025on-the-rate}} when $\phi_1,\phi_2$ have small local supports. The general case follows by a partition of unity.
\end{proof}

A direct consequence is the \emph{a priori} bound in {\cite[Lem 5.1]{benoist-liang2025on-the-rate}}.
\begin{lemma}\label{lem: a priori decay, int form, induced rep}
    Retaining the notation, let $G$ be a real reductive group and $H<G$ be a closed unimodular subgroup.
    Then uniformly in $g\in G$:
    \begin{equation*}
        \modinn{\Pi(g)\bff_1, \bff_2} \ll_{\phi_1,\phi_2} e^{-\varrho_{\glie}\kappa(g)} \int_{H\cap BgB} \modinn{\pi(h)\bfv_1, \bfv_2} \dif h.\qedineq
    \end{equation*}
\end{lemma}

\subsubsection*{A variant for semidirect products}
Given a semidirect product of lcsc groups $G\ltimes U$ and a closed subgroup $H<G$, we study induction from $HU$ to $GU$.
The goal is to simplify the integral from \autoref{lem: integral form, induced rep} in this special case.

Let $(\pi,\scrV)$ be a unitary representation of $HU$ and let $(\Pi,\scrH)\coloneq \Ind_{HU}^{GU}(\pi,\scrV)$. Then we have $(\Pi|_G, \scrH) = \Ind_{H}^{G}(\pi|_H, \scrV)$. Given an $H$-right-equivariant function $\bff\colon G\to \scrV$, the $\Pi(GU)$-action is given by
\begin{equation*}
    \Pi(gu)\bff(x) = \pi(x^{-1}gug^{-1}x).\bff(g^{-1}x)\left(\frac{\delta(g^{-1}x)}{\delta(x)}\right)^{\frac{1}{2}}, \qquad x\in G.
\end{equation*}
This allows us to express the coefficients on $GU$ induced from $HU$ by using the simpler model $\Ind_H^G$.
The same argument as \autoref{lem: integral form, induced rep} yields the integral formula.

\begin{lemma}\label{lem: integral form, variant HU to GU}
    For $\phi_1,\phi_2\in\Cc(G)$ and $\bfv_1,\bfv_2\in\scrV$, we have
    \begin{align*}
        & \inn{\Pi(gu)\rmI_H^G(\phi_1,\bfv_1), \rmI_H^G(\phi_2,\bfv_2)}\\
        &= \iint_{\substack{x\in G\\ h\in H}} \inn{\pi(h)\pi(x^{-1}gug^{-1}x)\bfv_1, \bfv_2}\phi'_1(g^{-1}x)\overline{\phi'_2(xh^{-1})} \left(\Delta_G(h)\Delta_H(h)\right)^{-\frac{1}{2}}\dif h \dif x,
    \end{align*}
    where $\phi'_i\coloneq \phi_i \delta^{1/2}$ for $i=1,2$.\qed
\end{lemma}

\subsection{A local product formula (descending)}\label{subsec: local product form}
Conversely, we derive a formula which helps control the inducing representation from the coefficients of the induced representation.

Let $F<H<G$ be a chain of closed subgroups and let $\pi$ be a unitary representation of $H$. Under certain condition on $(G,H,F)$ to be specified, we derive a local product formula for this restriction: \textbf{informally} and \textbf{locally},
\begin{equation*}
    (\Ind_H^G\pi)|_F \sim (\pi|_F) \otimes (\lambda_{G/H}|_F).
\end{equation*}
In comparison, one has $\Ind_H^G(\pi|_H)\cong \pi\otimes \lambda_{G/H}$ for a $G$-representation $\pi$.

Let $\calU\subset G/H$ be a unit neighborhood and $s\colon \calU\to G$ be a local measurable section to $G\to G/H$.     
Given $\phi\in\Cc(\calU)$ and $\bfv\in \scrV$, define
\begin{equation*}
    \rmJ(\phi, \bfv;s)(s(xH) h) = \phi(xH) \pi(h)^{-1}\bfv, \qquad\text{for $xH\in \calU$,  $h\in H$,}
\end{equation*}
and extend by 0 onto $G$. Then $\rmJ(\phi, \bfv;s)$ defines a measurable $H$-equivariant map from $G$ to $\scrV$ which is $\rmL^2$-integrable modulo $H$, \emph{i.e.} $\rmJ(\phi, \bfv; s)\in \scrH$.

\begin{lemma}\label{lem: smooth vec in local prod form, induced rep}
    Assume that $G,H$ are Lie groups and $s\colon \calU\to G$ is a local smooth section to $G\to G/H$. If $\phi \in\Ccinfty(\calU)$ and $\bfv\in\scrV^\infty$, then $\rmJ(\phi,\bfv;s) \in \scrH^\infty$.
\end{lemma}
\begin{proof}
    The smooth section $s$ gives a $\Cinfty$-diffeomorphism $p^{-1}(\calU)\simeq \calU\times H$. 
    Recall that we have chosen a smooth density on $G/H$ so that $G$-translation has smooth Radon--Nikodym derivatives.
    Write $\bff\coloneq \rmJ(\phi,\bfv)$.
    For $g$ close to $e$, the left translation by $g$ near $\supp\bff$ can be written as smooth maps under the coordinate $(u,h)$.
    One can show that for every differential operator $D\in \frakU(\glie)$, one can write $\Pi(D)\bff$ as a finite sum $\sum_i \phi_i(u)\pi(h)^{-1}\bfv_i$ for smooth functions $\phi_i\in\Ccinfty(\calU)$ and $H$-smooth vectors $\bfv_i\in \scrV^\infty$, whence $\Pi(D)\bff\in \scrH$, \emph{i.e.} $\bff$ is a smooth vector.
\end{proof}

\begin{definition}
    We say that the homogeneous space $G/H$ admits an \emph{$F$-equivariant local xxx section} if there exists an $F$-invariant open unit neighborhood $\calU$ in $G/H$ and an xxx section $s\colon \calU\to G$ of $G\to G/H$, which is $F$-equivariant as in $s(fxH) = f s(xH) f^{-1}$ for all $xH\in \calU$ and $f\in F$. Here ``xxx'' can be measurable, smooth, Nash, \emph{etc}.
\end{definition}

\begin{lemma}[Local product formula]\label{lem: local prod form, induced rep}
    Assume that $G/H$ admits an $F$-equivariant local measurable section $s\colon \calU\to G$.
    Then given $\phi_1,\phi_2\in\Cc(\calU)$ and $\bfv_1,\bfv_2\in \scrV$, we have
    \begin{equation*}
        \inn{\Pi(x)\rmJ(\phi_1, \bfv_1; s), \rmJ(\phi_2, \bfv_2; s)} = \inn{\lambda_{G/H}(x)\phi_1, \phi_2} \inn{\pi(x)\bfv_1, \bfv_2}, \qquad\text{for all $x\in F$.}
    \end{equation*}
\end{lemma}
\begin{proof}
    By the $F$-equivariance of $s$, one has for all $x\in F$ and $yH\in \calU$ that
    \begin{align*}
        \rmJ(\phi,\bfv;s)(x^{-1}s(yH)) = \pi(x).\rmJ(\phi,\bfv;s)(s(x^{-1}yH)) = \phi(x^{-1}yH)\pi(x)\bfv.
    \end{align*}
    Taking into account the possible Radon--Nikodym derivative, one concludes.
\end{proof}
    \section{Spherical domination of unitary representations}\label{sec: sph dom}
Let $G=KP$ be an lcsc group with an Iwasawa decomposition: $K<G$ is a compact subgroup while $P<G$ is a closed amenable subgroup. Let $M\coloneq K\cap P$.

Let $(\lambda_0, \rmL^2(G/P))$ be the quasi-regular representation on the homogeneous space $G/P=K/M$ equipped with the unique $K$-invariant probability measure. The \emph{Harish-Chandra spherical function} (wrt. $G=KP$) is given by
\begin{equation}\label{eq def: Xi0, sph fct}
    \Xi_0(g)\coloneq\Xi_0^G(g)\coloneq \inn{\lambda_0(g)\indicator_{K/M}, \indicator_{K/M}},
\end{equation}
extending the notion for real reductive groups.
Note that $\Xi_0(g)\in (0,1]$ for all $g\in G$.
Since the $\lambda_0$ is unitary, we have $\Xi_0(g) = \overline{\Xi_0(g^{-1})}=\Xi_0(g^{-1})$.

In this generality, the implication $(1)\Rightarrow (2)$ in Cowling--Haagerup--Howe's \autoref{thm chh} (Herz's \emph{principe de majoration}) remains true: for any tempered representation $(\pi, \scrV)$ of $G$ and any $K$-finite vectors $\bfv,\bfw\in \scrV$, one has (\emph{cf.} \cite[14.11.1, pp.~346--348]{wallach1992real})
\begin{equation*}
    \modinn{\pi(g)\bfv,\bfw} \leq \sqrt{\dim\langle{\pi(K)\bfv}\rangle\dim\langle{\pi(K)\bfw}\rangle} \Norm{\bfv}\Norm{\bfw} \Xi_0(g), \qquad\text{for all $g\in G$.}
\end{equation*}
Their observation has then been reformulated by \cite{samei-wiersma2024exotic,cowling2023decay} from the perspective of operator algebras.
In this section, we will take advantage of the formalism of their arguments and formulate this decay phenomenon in our general setting.

\begin{remark}\label{rem: iwasawa for LU}
    The application of this section is mainly intended for almost algebraic Lie groups $G$ with the following Iwasawa decomposition: let $G=L\ltimes U$ be a Levi decomposition, $K<L$ be a maximal compact subgroup, $P_0<L$ be a minimal parabolic subgroup, $P\coloneq P_0 U$ and thus $G=KP$.
    Note that $\Xi_0^G$ comes entirely from the Levi factor: $\Xi_0^{G}(lu) = \Xi_0^L(l)$ for all $l\in L,\, u\in U$.
\end{remark}


\subsection{Domination by $G$-spaces}
Let $G$ be an lcsc group. The following notion appeared in Benoist--Kobayashi \cite{benoist-kobayashi2022tempered2,benoist-kobayashi2023tempered4}.
\begin{definition}
    Given a closed subgroup $H<G$, say a unitary representation $(\pi,\scrV)$ is  \emph{$G/H$-dominated}, if there is a total subset $\scrV_0\subset \scrV$, such that for any $\bfv\in\scrV_0$, there exists some nonnegative function $f_\bfv\in\Cc(G/H)$ with 
    \begin{equation*}
        \modinn{\pi(g)\bfv, \bfv} \leq \inn{\lambda_{G/H}(g)f_\bfv, f_\bfv},\qquad \text{for all $g\in G$.}
    \end{equation*}
\end{definition}

We have the following induction principle for domination by $G$-spaces. The special case for $\rmL^2$-representations is proven in \cite[Prop 4.6]{benoist-kobayashi2023tempered4}.

\begin{lemma}\label{lem: induce domination by G-spaces}
    Let $F<H<G$ be closed subgroups, $(\pi,\scrV)$ be a unitary representation of $H$ and set $(\Pi,\scrH)\coloneq \Ind_H^G(\pi,\scrV)$. If $\pi$ is $H/F$-dominated, then $\Pi$ is  $G/F$-dominated.
\end{lemma}
\begin{proof}
    Let $\scrV_0\subset \scrV$ be a dense subspace of vectors with $H/F$-dominated coefficients. Continuing the notation of \autoref{subsec: integral form of induced rep}, we consider
    \begin{equation*}
        \scrH_0 \coloneq \setdef{\rmI_H^G(\phi, \bfv): \phi\in\Cc(G),\, \bfv\in\scrV_0},
    \end{equation*}
    which is a total subset of $\scrH$ by \autoref{lem: totality of I vec, int form, induced rep}. We claim that these vectors have $G/F$-dominated coefficients. Indeed, let $f_{\bfv}\in\Cc(H/F)$ be a nonnegative function satisfying
    \begin{equation}\label{eq intm: H/F-domination, in lemma inducing domination by G-space}
        \modinn{\pi(h)\bfv,\bfv} \leq \inn{\lambda_{H/F}(h)f_{\bfv}, f_{\bfv}}, \quad \text{for all $h\in H$.}
    \end{equation}
    Set $\wt f_{\bfv}\coloneq \rmI_H^G(\norm{\phi}, f_\bfv)\in \rmL^2(G/F)$, noting the natural isomorphism $\Ind_H^G\lambda_{H/F}\cong \lambda_{G/F}$. In addition, one has $\wt f_{\bfv} \in \Cc(G/F)$ and $\wt f_{\bfv}\geq 0$ since both $\phi$ and $f_{\bfv}$ are nonnegative with compact support.
    We thus apply the integral formula of the associated matrix coefficients (\autoref{lem: integral form, induced rep}): by setting $\psi\coloneq \norm{\phi}\delta_{G/H}^{1/2}$, we deduce from \eqref{eq intm: H/F-domination, in lemma inducing domination by G-space} that
    \begin{align*}
        & \modinn{\Pi(g)\rmI(\phi,\bfv), \rmI(\phi,\bfv)}\\
        & = \norm{\iint_{\substack{x\in G\\ h\in H}} \inn{\pi(h)\bfv, \bfv} \psi(g^{-1}x) \overline{\psi(xh^{-1})} (\Delta_G(h)\Delta_H(h))^{-\frac{1}{2}} \dif h \dif x}\\
        &\leq \iint_{\substack{x\in G\\ h\in H}} \inn{\lambda_{H/F}(h)\bfv, \bfv} \norm{\psi(g^{-1}x)} \norm{\psi(xh^{-1})} (\Delta_G(h)\Delta_H(h))^{-\frac{1}{2}} \dif h \dif x\\
        &= \inn{\lambda_{G/F}(g)\wt f_{\bfv}, \wt f_{\bfv}},
    \end{align*}
    uniformly in $g\in G$, proving that $\Pi$ is $G/F$-dominated.
\end{proof}

\subsection{A weighted spherical $\rmL^1$-norm}
\begin{definition}
    For a measurable function $f$ on $G$, define its \emph{spherical quadratic mean} by
    \begin{equation*}
        \calA f(x) \coloneq \left(\int_K \int_K \norm{f(k_1 x k_2)}^2 \dif k_1 \dif k_2\right)^{\frac{1}{2}}.
    \end{equation*}
    This averaging can be traced back to Herz \cite{herz1970sur-le-phenomene}.
    If $f\in\Cc(G)$, then $\calA f\in\Ccgk_{\geq 0}$. Define
    \begin{equation*}
        \Normo{f}\coloneq \int_G \calA f(x) \Xi_0(x) \dif x.
    \end{equation*}
\end{definition}
\begin{remark}\label{rem: symmetry of Xi0 and 0-norm}
    Since $\Xi_0 = \Xi_0^{\spcheck}$, we have $\Normo{f} = \Normo{f^*}$.
\end{remark}

\begin{lemma}\label{lem: RMS average and convolution}
    $\calA(f_1 * f_2) \leq \calA f_1 * \calA f_2$.
\end{lemma}
\begin{proof}
    Since $\norm{f_1*f_2}\leq \norm{f_1}*\norm{f_2}$ and $\calA\norm{f_i}=\calA f_i$, it suffices to prove the assertion for $\norm{f_1}, \norm{f_2}$. We may thus assume $f_1, f_2 \geq 0$.
    Since $K$ is compact, the left Haar measure on $G$ is $K$-bi-invariant, whence by Fubini and Cauchy--Schwarz,
    \begin{align*}
        & \norm{f_1 * f_2(k_1 x k_2)} = \int_G f_1(k_1 y) f_2(y^{-1}x k_2) \dif y\\
        &= \int_G \int_{K} f_1(k_1y k_0) f_2(k_0^{-1}y^{-1}xk_2) \dif k_0 \dif y\\
        &\leq \int_G \left(\int_K f_1(k_1 y k_3)^2\dif k_3\right)^{\frac{1}{2}} \left(\int_K f_2(k_4 y^{-1}x k_2)^2 \dif k_4\right)^{\frac{1}{2}} \dif y.
    \end{align*}
    Write $F(k_1,k_2,x,y)\coloneq \left[\int_K f_1(k_1 y k_3)^2\dif k_3\int_K f_2(k_4 y^{-1}x k_2)^2 \dif k_4\right]^{1/2}$. Then
    \begin{align*}
        & \calA(f_1 * f_2)(x) = \left(\iint_{K\times K} \norm{f_1 * f_2(k_1 x k_2)}^2 \dif k_1 \dif k_2\right)^{\frac{1}{2}}\\
        &\leq \left(\iint_{K\times K} \left(\int_G F(k_1,k_2,x,y)\dif y \right)^2 \dif k_1 \dif k_2 \right)^{\frac{1}{2}}.
    \end{align*}
    Then by Minkowski's integral inequality, we have
    \begin{align*}
        &\left(\iint_{K\times K} \left(\int_G F(k_1,k_2,x,y)\dif y \right)^2 \dif k_1 \dif k_2 \right)^{\frac{1}{2}}\\
        &\leq \int_G \left(\iint_{K\times K} F(k_1,k_2,x,y)^2\dif k_1 \dif k_2\right)^{\frac{1}{2}} \dif y\\
        &= \int_G \calA f_1(y) \calA f_2(y^{-1}x) \dif y = \calA f_1 * \calA f_2(x).
    \end{align*}
    We conclude that $\calA(f_1 * f_2)(x) \leq \calA f_1 * \calA f_2(x)$ for all $x\in G$.
\end{proof}

Denote by $\Ccgk$ the *-subalgebra of $K$-bi-invariant functions in $\Cc(G)$.
\begin{lemma}\label{lem: spherical fn def star character on K-bi-inv}
    For any $f_1, f_2 \in \Ccgk$, we have
    \begin{equation*}
        \int_G (f_1* f_2) \Xi_0 = \int_G f_1 \Xi_0 \int_G f_2 \Xi_0.
    \end{equation*}
\end{lemma}
\begin{proof}
    Indeed, since the representation $\lambda_0$ is spherical in the sense that $\rmL^2(K/M)^K = \bbC\indicator_{K/M}$, the functional $\Ccgk \to \bbC$ defined by
    \begin{equation*}
        f\mapsto \inn{\lambda_0(f)\indicator_{K/M}, \indicator_{K/M}} = \int_G f(x)\Xi_0(x)\dif x
    \end{equation*}
    is a character of the convolution algebra $\Ccgk$.
\end{proof}

\begin{lemma}\label{lem: norm (0) as a star norm}
    $\Normo{\cdot}$ defines a *-algebra norm on $\Cc(G)$. More precisely, it is a positive definite norm on $\Cc(G)$ which satisfies:
    \begin{enumerate}
        \item $\Normo{f_1 * f_2} \leq \Normo{f_1} \Normo{f_2}$ for all $f_1,f_2\in\Cc(G)$,
        \item $\Normo{f^*} = \Normo{f}$ for all $f\in\Cc(G)$.
    \end{enumerate}
\end{lemma}
\begin{proof}
    The triangle inequality follows from the Minkowski inequality $\calA(f_1 + f_2) \leq \calA f_1 + \calA f_2$.
    (1) follows from \autoref{lem: RMS average and convolution} and \autoref{lem: spherical fn def star character on K-bi-inv}. (2) follows from \autoref{rem: symmetry of Xi0 and 0-norm}.
\end{proof}

\subsection{Domination by the spherical function}
The following formulation is due to Cowling \cite{cowling2023decay} for semisimple Lie groups.
\begin{theorem}\label{thm: tempered decay / domination by Xi, equiv def}
    Let $G=KP$ be an lcsc group with an Iwasawa decomposition and let $\Xi_0$ be given as in \eqref{eq def: Xi0, sph fct}.
    For a unitary representation $(\pi,\scrV)$ of $G$, TFAE:
    \begin{enumerate}[label=(\alph*)]
        \item $\opnorm{\pi(f)} \leq \Norm{f}_{(0)}$ for all $f\in\Cc(G)$.
        \item $\calA\!\inn{\pi(\cdot)\bfv,\bfw}\leq \Norm{\bfv}\Norm{\bfw} \Xi_0(\cdot)$ on $G$ for all $\bfv,\bfw\in\scrV$.
        \item $\modinn{\pi(\cdot)\bfv,\bfw} \leq \sqrt{\dim\langle \pi(K)\bfv\rangle \dim\langle \pi(K)\bfw\rangle} \Norm{\bfv}\Norm{\bfw}\Xi_0(\cdot)$ on $G$ for all $\bfv,\bfw\in\scrV^{(K)}$.
        \item $\pi$ is $G/P$-dominated.
        \item There is a total subset $\scrV_0\subset\scrV$, such that $\inn{\pi(\cdot)\bfv,\bfv}$ are dominated by multiples of $\Xi_0^{1-\varepsilon}$ over $G$, for all $\varepsilon>0$ and $\bfv\in\scrV_0$.
        \item $\opnorm{\pi(f)}\leq \opnorm{\lambda_G(\norm{f})}$ for all $f\in\Cc(G)$.
        \item $\opnorm{\pi(f)}\leq \opnorm{\lambda_G(f)}$ for all $f\in\Cc(G)_{\geq 0}$.
    \end{enumerate}
    If $K$ is a compact Lie group, then (c) admits the variant
    \begin{enumerate}
        \item[(c')] there exists a Sobolev norm $\Norm{\cdot}_{S}$ on the subspace $\scrV^{\infty}$ of $K$-smooth vectors, such that $\modinn{\pi(\cdot)\bfv,\bfw} \leq \Norm{\bfv}_S \Norm{\bfw}_S \Xi_0(\cdot)$ over $G$ for all $\bfv,\bfw\in\scrV^{\infty}$.
    \end{enumerate}
    If $\pi$ is irreducible, then (e) can be simplified to
    \begin{enumerate}
        \item[(e')] There is a nonzero $\bfv\in\scrV$, such that $\modinn{\pi(\cdot)\bfv,\bfv}\ll_{\varepsilon}\Xi_0^{1-\varepsilon}$ for all $\varepsilon>0$.
    \end{enumerate}
    Finally, if $G$ is a reductive algebraic group over a local field (or more generally a Kunze--Stein group), then the above statements are equivalent to $\pi$ being tempered.
\end{theorem}

\begin{definition}\label{def: Xi0-domination}
    We say that a unitary representation $\pi$ of $G$ is \emph{$\Xi^G_0$-dominated}, if it satisfies one (and hence all) of the conditions in \autoref{thm: tempered decay / domination by Xi, equiv def}.
\end{definition}

\begin{remark}\label{rems on Xi0-domination}
    (1) The condition (a) implies that $\pi$ is $\Xi_0$-dominated iff every irreducible representation in its support is so.

    (2) Tempered representations are $\Xi_0$-dominated.
\end{remark}

Now we proceed to prove \autoref{thm: tempered decay / domination by Xi, equiv def}.
The implications $(b)\Rightarrow (c) \Rightarrow (c')$ are proven in exactly the same way as in \cite{cowling2023decay}, while $(c)/(c') \Rightarrow (d) \Rightarrow (e)$ and $(f)\Rightarrow (g)$ are straightforward. The last statement regarding reductive groups follows from \autoref{thm chh}; for Kunze--Stein groups, see \cite{cowling1978the-kunze-stein,cowling-haagerup1988almost}.
The simplification from $(e)$ to $(e')$ is a direct consequence of the following behavior of $\Xi_0$ under compact perturbations.
To complete the proof, we will subsequently prove $(a)\Rightarrow (b)$, $(e) \Rightarrow (a)$, $(d)\Rightarrow (f)$ and $(g)\Rightarrow (a)$.
\begin{lemma}
    Given any compactum $B\Subset G$. Then for any $a,b\in B$, we have the uniform estimate $\Xi_0(a^{-1}xb)\ll_{B} \Xi_0(x)$ for $x\in G$.
\end{lemma}
\begin{proof}
    Consider the quasi-regular representation $(\lambda_0,\rmL^2(K/M))$. Since the orbital map $g\mapsto \lambda_0(g)\indicator_{K/M}$ is continuous and takes values in positive continuous functions on $K/M$, we have $\lambda_0(g)\indicator_{K/M}\ll_B \indicator_{K/M}$ uniformly for $g\in B$. Therefore, for $a,b\in B$,
    \begin{equation*}
        \Xi_0(a^{-1}xb) = \inn{\lambda_0(x)\lambda_0(b)\indicator_{K/M}, \lambda_0(a)\indicator_{K/M}} \ll_{B} \inn{\lambda_0(x)\indicator_{K/M}, \indicator_{K/M}} = \Xi_0(x).\qedhere
    \end{equation*}
\end{proof}

The implication $(a)\Rightarrow (b)$ follows by applying the following lemma to the matrix coefficient $\phi(x)=\inn{\pi(x)\bfv,\bfw}$ with $\Norm{\bfv}=\Norm{\bfw}=1$.
\begin{lemma}\label{lem: int bound iff rms average bound by spherical function}
    For a continuous function $\phi$ on $G$, TFAE:
    \begin{enumerate}
        \item $\norm{\int_G f\phi} \leq \Normo{f}$ for all $f\in\Cc(G)$;
        \item $\calA\phi\leq \Xi_0$.
    \end{enumerate}
\end{lemma}
\begin{proof}
    $(2)\Rightarrow (1)$ follows from Cauchy--Schwarz which implies $\norm{\int_G f\phi} \leq \int_G \calA f \calA \phi$.
    
    Let us prove $(1)\Rightarrow (2)$.
    Given any $F\in\Ccgk$ with $F\geq 0$, define the function $f(x) \coloneq \overline{\phi(x)} F(x)$ so that $f\in\Cc(G)$. The $K$-bi-invariance of $F$ implies $\calA f = F\calA\phi$ and
    \begin{equation*}
        \int_G f\phi = \int_G F\norm{\phi}^2 = \int_G F (\calA\phi)^2,
    \end{equation*}
    whence property (1) yields
    \begin{equation*}
        0\leq \int_G F\calA\phi\,\Xi_0 - \int_G F(\calA\phi)^2 = \int_G F\calA\phi \,(\Xi_0-\calA\phi).
    \end{equation*}
    Since this holds for every nonnegative $F\in\Ccgk$, one obtains $\calA\phi\leq \Xi_0$.
\end{proof}

To prove $(e)\Rightarrow (a)$ and $(d)\Rightarrow (f)$, we need the following spectral radius formula.
\begin{lemma}[{\cite[(11)]{cowling-haagerup1988almost}}]\label{lem: opnorm of pi(f), spectral radius formula}
    Let $(\pi,\scrV)$ be a unitary representation of an lcsc group $G$. Given a dense subspace $\scrV_0\subset \scrV$ and a function $f\in\Cc(G)$, we have
    \begin{equation*}
        \opnorm{\pi(f)} = \sup_{\bfv\in \scrV_0} \lim_{n\to\infty} \Innerprod{\pi\!\left((f^* * f)^{*n}\right) \bfv, \bfv}^{\frac{1}{2n}}.\qedineq
    \end{equation*}
\end{lemma}

\begin{proof}[Proof of $(e)\Rightarrow (a)$]\renewcommand{\qedsymbol}{}
    For every $\varepsilon\in (0,1)$ and every vector $\bfv$ in some dense subspace $\scrV_0$, there is a constant $C=C(\varepsilon, \bfv)$ such that $ \modinn{\pi(g)\bfv,\bfv} \leq C\, \Xi_0(g)^{1-\varepsilon}$ for all $g\in G$.

    Let $f\in \Cc(G)$ and $\bfv\in \scrV_0$ be given.
    By H\"older's inequality, we have
    \begin{align}
        &\modinn{\pi\!\left((f^* * f)^{*n}\right) \bfv, \bfv} = \norm{\int_G (f^* * f)^{*n}(x) \inn{\pi(x)\bfv,\bfv} \dif x}\nonumber\\
        &\leq C\int_G \norm{(f^* * f)^{*n}(x)} \Xi_0(x)^{1-\varepsilon} \dif x\nonumber \\
        &\leq C \left(\int_G \norm{(f^* * f)^{*n}(x)} \Xi_0(x) \dif x\right)^{1-\varepsilon} \left(\int_G \norm{(f^* * f)^{*n}} \right)^{\varepsilon}.\label{eq intm: dominate by epsilon power}
    \end{align}
    Since $\Xi_0$ is $K$-bi-invariant, we deduce
    \begin{align*}
        & \int_G \norm{(f^* * f)^{*n}(x)} \Xi_0(x) \dif x \leq \int_G \calA\!\left((f^* * f)^{*n}\right) \Xi_0 & (\textup{\small Cauchy--Schwarz})\\
        & \leq \int_G \left(\calA f^* * \calA f\right)^{*n} \Xi_0 & (\textup{\small by \autoref{lem: RMS average and convolution}})\\
        & = \left(\int_G (\calA f^*) \Xi_0\right)^n \left(\int_G (\calA f) \Xi_0\right)^n = \Normo{f}^{2n}. & (\textup{\small by \autoref{lem: spherical fn def star character on K-bi-inv}})
    \end{align*}
    Moreover, since Young's inequality implies $\int_G \norm{(f^* * f)^{*n}} \leq \Norm{f}_{1}^{2n}$, we get from \eqref{eq intm: dominate by epsilon power}
    \begin{align*}
        \Innerprod{\pi\!\left((f^* * f)^{*n}\right) \bfv, \bfv}^{\frac{1}{2n}} \leq C^{\frac{1}{2n}} \Normo{f}^{1-\varepsilon} \Norm{f}_{1}^{\varepsilon}.
    \end{align*}
    By sending $n\to +\infty$ and then $\varepsilon\to 0+$, we deduce that
    \begin{equation*}
        \lim_{n\to\infty} \Innerprod{\pi\!\left((f^* * f)^{*n}\right) \bfv, \bfv}^{\frac{1}{2n}} \leq \Normo{f}, \quad \text{for all $\bfv\in \scrV_0$}.
    \end{equation*}
    Then $(a)$ follows from \autoref{lem: opnorm of pi(f), spectral radius formula}. 
\end{proof}

\begin{proof}[Proof of $(d)\Rightarrow (f)$]\renewcommand{\qedsymbol}{}
    Let $\bfv\in\scrV$ be a vector whose diagonal matrix coefficient is dominated by that of some nonnegative $\xi\in C(G/P)$. Given $f\in\Cc(G)$, we have
    \begin{equation*}
        \modinn{\pi((f^* * f)^{*n})\bfv, \bfv} \leq \inn{\lambda_0((\norm{f}^* * \norm{f})^{*n})\xi, \xi} \leq \opnorm{\lambda_0(\norm{f})}^{2n}\Norm{\xi}^2 \leq \opnorm{\lambda_G(\norm{f})}^{2n}\Norm{\xi}^2,
    \end{equation*}
    where the last inequality follows from the amenability of $P$. Taking $2n$-th roots and then applying \autoref{lem: opnorm of pi(f), spectral radius formula} yield $(f)$.
\end{proof}

\begin{proof}[Proof of $(g)\Rightarrow (a)$]\renewcommand{\qedsymbol}{}
    Decomposing $f\in\Cc(G)$ into the positive and negative parts of its real and imaginary parts, we obtain 
    $$ \opnorm{\pi(f)} \leq 4\opnorm{\lambda_G(\norm{f})} \leq 4\Normo{f},$$
    since $\lambda_G$ is $G/P$-dominated and hence satisfies $(a)$ by what we have proven above. By \autoref{lem: norm (0) as a star norm}, we further deduce
    $$ \opnorm{\pi(f)}^{2n} = \opnorm{\pi((f^* * f)^{*n})} \leq 4\Normo{(f^* * f)^{*n}} \leq 4\Normo{f}^{2n}.$$
    Taking $2n$-th roots and sending $n\to \infty$ yield $(a)$.
\end{proof}
    
    This concludes the proof of \autoref{thm: tempered decay / domination by Xi, equiv def}. \hfill\qed

    \section{Levi-tempered domination and parabolic induction}\label{sec: LTD BK}

\subsection{LTD: Levi-tempered domination}
Let $G=L\ltimes U$ be an almost algebraic Lie group with its Levi decomposition, where $L$ is real reductive and $U$ is unipotent. 
Fix the Iwasawa decomposition of $G$ as in \autoref{rem: iwasawa for LU}.
The Harish-Chandra spherical function satisfies $\Xi^G_0(lu) = \Xi^L_0(l)$ for all $l\in L,\,u\in U$.
\begin{definition}
    Say the almost algebraic Lie group $G$ has the \emph{Levi-tempered domination property} (\emph{LTD} for short), if any Levi-tempered (\emph{i.e.}~$L$-tempered) unitary representation of $G$ is $\Xi_0^G$-dominated (\autoref{def: Xi0-domination}).
\end{definition}
\begin{remark}\label{rem: LTD for irrep}
    Since both $L$-temperedness and $\Xi^G_0$-domination are preserved under weak equivalence (\autoref{rems on Xi0-domination}), it is equivalent to restrict to the $G$-irreducible $L$-tempered unitary representations in the definition of LTD.
\end{remark}

Later in \autoref{subsec: example non-tempered}, we will provide a non-tempered Levi-tempered representation to distinguish two notions.
Now we consider the permanence property of LTD.

\begin{lemma}\label{lem: for LTD, LU and L0U are equivalent}
    $L\ltimes U$ has LTD iff its identity component $L^{\circ}\ltimes U$ has LTD.
\end{lemma}
\begin{proof}
    Let $K$ be a maximal compact subgroup of $L$. Then $K^{\circ} = K\cap L^{\circ}$ and $\Xi^L_{0}|_{L^{\circ}} = \Xi_0^{L^{\circ}}$.
    We can find $k_1,\dots,k_m\in K$ so that $L = \sqcup_{j=1}^{m} k_j L^{\circ}$. By $K$-bi-invariance of the spherical function, we have $\Xi_0^L(k_j l_0)=\Xi_0^{L^\circ}(l_0)$.

    If $L^{\circ}\ltimes U$ has LTD, then given any $L$-tempered unitary representation $(\pi,\scrV)$ of $L\ltimes U$, its restriction to $L^{\circ}\ltimes U$ is $\Xi_0^{L^{\circ}}$-dominated. Hence, given any $\bfv\in \scrV^{\infty}$, given any $l=k_j l_0\in L$ and $u\in U$, we have the uniform decay in $l$:
    \begin{equation*}
        \modinn{\pi(lu)\bfv,\bfv} = \modinn{\pi(l_0 u)\bfv, \pi(k_j)^{-1}\bfv} \ll \Xi^{L^\circ}(l_0) = \Xi^L(l).
    \end{equation*}

    Conversely, assume that $L\ltimes U$ has LTD. Given any $L^{\circ}$-tempered unitary representation $\pi$ of $L^{\circ}U$, the induction $\Pi\coloneq \Ind_{L^{\circ}U}^{LU}\pi$ is $L$-tempered and hence $\Xi_0^{L}$-dominated. But since $L^{\circ}U$ has finite index in $LU$, the restriction $\Pi|_{L^\circ U}$ contains $\pi$ as a subrepresentation, which implies that $\pi$ is $\Xi_0^{L^{\circ}}$-dominated.
\end{proof}

\begin{lemma}\label{lem: for LTD, LU and [L,L]U are equivalent}
    $L\ltimes U$ has LTD iff the subgroup $[L,L]\ltimes U$ has LTD.
\end{lemma}
\begin{proof}
    The same argument as above shows if $[L,L]U$ has LTD, then so does $LU$.

    Conversely, assume $LU$ has LTD. Write $S=[L,L]$.
    Let $\pi$ be an $S$-tempered representation of $SU$. The induced unitary representation $\Pi\coloneq \Ind_{SU}^{LU} \pi$ is then $L$-tempered and hence $\Xi_0^{LU}$-dominated. Since $SU\lhd LU$, the restriction $\Pi|_{SU}$ is a direct integral of conjugates of $\pi$, parametrized by $LU/SU$. In particular, we have the weak containment $\pi\prec \Pi|_{SU}$. But since $\Xi_0^{LU}|_{SU} = \Xi_0^{SU}$, the restriction $\Pi|_{SU}$ is $\Xi_0^{SU}$-dominated, and therefore the same holds for $\pi$ by weak containment.
\end{proof}

Combining the two lemmas above, we derive the following criterion.
\begin{lemma}\label{lem: LTD permanence}
    An almost algebraic Lie group $L\ltimes U$ has LTD iff its semialgebraic subgroup $[L^\circ, L^\circ]\ltimes U$ does so.\qed
\end{lemma}

\subsection{LTD implies BK}
    Let $G$ be a reductive almost algebraic group and $Q<G$ be a parabolic subgroup.
    Consider the following statements on unitary representations $\pi$ of $Q$:
    \begin{align*}
        \text{BK($G\Leftarrow Q$): } & \text{If $\pi$ is Levi-tempered, then $\Ind_Q^G\pi$ is $G$-tempered.}\\
        \text{BK($G\Rightarrow Q$): } & \text{If $\Ind_Q^G\pi$ is $G$-tempered, then $\pi$ is Levi-tempered.}\\
        \text{BK($G\Leftrightarrow Q$): } & \text{BK($G\Leftarrow Q$) and BK($G\Rightarrow Q$).}
    \end{align*}
    The current setting is slightly more general than Benoist--Kobayashi's conjecture since we allow more parabolic subgroups (see \autoref{subsec: real red gps}).

    In the rest of this section, we prove the descending direction BK($G\Rightarrow Q$) in general. Conversely, we show that if $Q$ has the LTD property, then the ascending direction BK($G\Leftarrow Q$) holds. The proof of \autoref{conj bk: parabolic induction} is completed once we prove LTD for almost algebraic Lie groups in \autoref{sec: LTD}.
    We start with the converse direction.
    
    \begin{lemma}\label{lem: LTD implies BK Q to G}
        If $Q$ has LTD, then BK($G\Leftarrow Q$) holds.
    \end{lemma}

    The estimates on parabolic inductions with trivial unipotent action is classical. For instance, a slight modification of the proof in \cite[Prop 7.14, pp.~186--187]{knapp1986representation} suffices. For the sake of completeness, we give a cleaner proof using domination.

    \begin{lemma}\label{lem: Xi0Q-domination induces Xi0G-domination}
        Given a unitary representation $\pi$ of $Q$ which is $\Xi_0^Q$-dominated, the unitary induction $\Ind_{Q}^G\pi$ is $\Xi_0^G$-dominated.
    \end{lemma}
    \begin{proof}
        Let $K<G$ be a maximal compact subgroup and let $P_0<G$ be a minimal parabolic subgroup satisfying $P_0 < Q$. 
        Then $Q=(Q\cap K)P_0$ gives an Iwasawa decomposition of $Q$, \emph{cf.}~\autoref{rem: iwasawa for LU}.
        Since $\pi$ is $\Xi_0^Q$-dominated, $\pi$ is also $Q/P_0$-dominated (\autoref{thm: tempered decay / domination by Xi, equiv def}).
        Inducing the domination (\autoref{lem: induce domination by G-spaces}), we deduce that $\Ind_Q^G\pi$ is $G/P_0$-dominated and hence $G$-tempered.
    \end{proof}

\subsection{BK: tempered parabolic induction}
    \begin{lemma}\label{lem: BK G to Q}
        BK($G\Rightarrow Q$) holds.
    \end{lemma}
    The main idea is that the Levi-restriction of a parabolic induction locally admits a product formula as in \autoref{subsec: local product form}. A more classical approach is through the noncompact picture of parabolic induction \cite[\S VII.1]{knapp1986representation}.

    Following the notation in \autoref{subsec: real red gps}, we have $Q=LN$ the Levi decomposition with $L=Q\cap \theta Q$ and opposite unipotent radical $\Nbar=\theta N$. Then $\calU\coloneq p_{G/Q}(\Nbar)$ is an open unit neighborhood in $G/Q$. Since the multiplication $\Nbar\times Q\to G$ is a diffeomorphism onto its image (\autoref{lem: open cell ass w parabolic}), we can define
    \begin{equation*}
        s\colon \calU\longrightarrow G, \qquad s(\nbar Q) = \nbar \quad (\nbar \in \Nbar).
    \end{equation*}
    It is clear that $s$ is an $L$-equivariant local smooth (in fact Nash) section of $p_{G/Q}$.

    Therefore, we can apply the local product formula (\autoref{lem: local prod form, induced rep}) to $(G, Q, L)$: given $\phi \in \Ccinfty(\Nbar)$ and $\bfv\in\scrV^\infty$, set $\bff\coloneq \rmJ(\phi,\bfv;s)\in \scrH^\infty$ (\autoref{lem: smooth vec in local prod form, induced rep}); then we have
    \begin{equation}\label{eq intm: Pi coeff on L}
        \inn{\Pi(l) \bff, \bff} = \inn{\lambda_{\Nbar}(l)\phi, \phi} \inn{\pi(l)\bfv, \bfv},\qquad \text{for all $l\in L$},
    \end{equation}
    where $(\lambda_{\Nbar}, \rmL^2(\Nbar))$ is the Koopman representation of $L$ associated with the adjoint action on $\Nbar$. We have implicitly used the fact that $\Nbar\subset G/Q$ is open $L$-invariant.

    The Cartan subspace $A=\exp\alie$ of $G$ is also contained in $L$. In the rest of the proof, we write $\kappa\colon L\to \alie/\wt W_L$ the associated Cartan projection of $L$.

    \begin{lemma}\label{lem: est int Ad(L) on Nbar}
        If $\phi$ is nonnegative and positive near the identity, then uniformly for $l\in L$,
        \begin{equation*}
            \inn{\lambda_{\Nbar}(l)\phi,\phi} \asymp_{\phi} e^{-\varrho_{\bar{\nlie}}\kappa(l)}.
        \end{equation*}
    \end{lemma}
    \begin{proof}
        Since $\Nbar$ is unipotent, the exponential map $\exp\colon \overline{\nlie} \to \Nbar$ is an $L$-equivariant diffeomorphism and pulls $\dif\nbar$ back to the Lebesgue measure. For $\psi\coloneq \exp^*\!\phi$, we have
        \begin{equation*}
            \inn{\lambda_{\Nbar}(l)\phi,\phi} = \inn{\lambda_{\nbar}(l)\psi,\psi},\qquad \text{for all $l\in L$,}
        \end{equation*}
        where $(\lambda_{\nbar}, \rmL^2(\nbar))$ is the Koopman representation of $L$.
        We conclude by \autoref{lem: rho fun and volume decay}.
    \end{proof}

    \begin{proof}[Proof of \autoref{lem: BK G to Q}]
    Since $\Pi$ is tempered, we have by (c') of \autoref{thm: tempered decay / domination by Xi, equiv def} that
    \begin{equation*}
        \modinn{\Pi(g)\bff, \bff} \ll_{\bff} \Xi_0^G(g), \qquad \text{uniformly for $g\in G$.}
    \end{equation*}
    Feeding back to \eqref{eq intm: Pi coeff on L} and applying \autoref{lem: est int Ad(L) on Nbar}, we deduce
    \begin{equation*}
        \modinn{\pi(l)\bfv, \bfv} \ll_\bfv e^{\varrho_{\bar{\nlie}}\kappa(l)} \Xi_0^G(l), \qquad \text{uniformly for $l\in L$.}
    \end{equation*}
    Recall from \eqref{eq ppty: harish-chandra sph fct est} that the Harish-Chandra spherical function satisfies
    \begin{equation*}
        \Xi_0^G(g) \ll_{\varepsilon} \bigexp{-\frac{1-\varepsilon}{2}\varrho_{\glie}\kappa(g)}, \qquad \text{uniformly for $g\in G$},
    \end{equation*}
    for all $\varepsilon>0$,
    whence we further deduce
    \begin{equation*}
        \modinn{\pi(l)\bfv, \bfv} \ll_{\bfv,\varepsilon} \bigexp{\left(\varrho_{\bar{\nlie}}-\frac{1-\varepsilon}{2}\varrho_\glie\right)\!\left(\kappa(l)\right)}, \qquad \text{uniformly for $l\in L$.}
    \end{equation*}
    Note that $\varrho_{\nlie} = \varrho_{\bar{\nlie}}$ and $\varrho_\glie = \varrho_\frakl + 2\varrho_\nlie$, whence
    \begin{equation*}
        \varrho_{\bar{\nlie}}-\frac{1-\varepsilon}{2}\varrho_\glie = -\frac{1}{2}\varrho_{\frakl}+\frac{\varepsilon}{2}\varrho_{\glie} \leq -\frac{1-\varepsilon'}{2}\varrho_\frakl \quad \text{on $[\llie,\llie]$,}
    \end{equation*}
    since $\varrho_\glie\asymp\varrho_\llie$ is only true on $[\llie,\llie]$.
    By the estimates of $\Xi_0^L$, it follows that
    \begin{equation*}
        \modinn{\pi(l)\bfv, \bfv} \ll_{\bfv, \varepsilon''} \Xi_0^L(l)^{1-\varepsilon''},\qquad \text{uniformly for $l\in [L^\circ, L^\circ]$, for all $\varepsilon''>0$.}
    \end{equation*}
    This shows $\pi$ is $[L^\circ, L^\circ]$-tempered (\autoref{thm: tempered decay / domination by Xi, equiv def}) and hence $L$-tempered.
    \end{proof}

    \section{Tempered reductive induction}\label{sec: red ind}
Let $G$ be a real reductive group and $H<G$ be a reductive semialgebraic subgroup. In this section, we characterize tempered induction from $H$ to $G$.

To fix the notation, choose Cartan subspaces $\alie_H \subset \alie$ and endow them the Euclidean norm restricted from $B_\theta$ (\autoref{subsec: real red gps}). Denote by $\kappa_H\colon H\to \alie_H/\wt W_H$ and $\kappa\colon G\to \alie/\wt W_G$ the Cartan projections. We have $\kappa_H(h) \in \wt W_G.\kappa(h)$ for all $h\in H$. 


The main result in this section is the reductive subgroup case of \autoref{mythm: tempered induction to reductive}.

\begin{theorem}[Tempered reductive induction]\label{thm: tempered reductive induction}
    Let $G$ be a real reductive group and $H<G$ be a reductive semialgebraic subgroup.
    For a unitary representation $(\pi, \scrV)$ of $H$, TFAE:
    \begin{enumerate}
        \item{[temperedness]} $(\Pi, \scrH)\coloneq \Ind_H^G (\pi, \scrV)$ is $G$-tempered.
        \item{[uniform decay]} For any smooth vectors $\bfv_1,\bfv_2\in \scrV^\infty$ and $\varepsilon>0$, one has
        \begin{equation*}
            \modinn{\pi(h) \bfv_1, \bfv_2} \ll_{\bfv_1,\bfv_2,\varepsilon} \bigexp{\frac{1}{2}(\varrho_{\glie/\hlie}-\varrho_{\hlie})(\kappa_H(h)) + \varepsilon|\kappa_H(h)|}, \qquad \text{for all $h\in H$.}
        \end{equation*}
        \item{[weighted $\rmL^{2+}$]} For a total subset of $\bfv \in \scrV$, one has
        \begin{equation*}
            \inn{\pi(\cdot)\bfv,\bfv} e^{-\frac{1}{2}\varrho_{\glie/\hlie}\kappa_H(\cdot)} \in \rmL^{2+}([H^\circ, H^\circ]).
        \end{equation*}
    \end{enumerate}
\end{theorem}

For the proof, we will always assume $G$ to be nonamenable, for otherwise the statements are trivial.
We also take into account the following variant conditions:
\textit{
\begin{enumerate}
    \item[(2')] {[uniform decay]} For any smooth vector $\bfv\in \scrV^\infty$ and $\varepsilon>0$, one has
    \begin{equation*}
        \modinn{\pi(h) \bfv, \bfv} \ll_{\bfv,\varepsilon} \bigexp{\varrho_{\glie/\hlie}\kappa_H(h)-\frac{1-\varepsilon}{2}\varrho_{\glie}\kappa_H(h)}, \qquad \text{for all $h\in H$.}
    \end{equation*} 
    \item[(3')] {[weighted $\rmL^{2+}$]} For all $\bfv \in \scrV^\infty$, one has
        \begin{equation*}
            \inn{\pi(\cdot)\bfv,\bfv} e^{-\frac{1}{2}\varrho_{\glie/\hlie}\kappa_H(\cdot)} \in \rmL^{2+}([H^\circ, H^\circ]).
        \end{equation*}
\end{enumerate}
}

\begin{lemma}
    (2') $\Rightarrow$ (2) $\Rightarrow$ (3') $\Rightarrow$ (3).
\end{lemma}
\begin{proof}
    (2') $\Rightarrow$ (2) follows from the uniform Lipschitz property of $\varrho_\glie$ on $\alie_H$.
    (2) $\Rightarrow$  (3') follows from the $K A K$-integral formula of the real semisimple group $[H^\circ, H^\circ]$.
\end{proof}

\subsection{Reductive induction: ascending}
For reductive induction, we continue the approach in \cite[\S 6.2]{benoist-liang2025on-the-rate}.
Although it will suffice to prove (3) implies (1), we choose to include a separate proof for (2) implies (1) since the intermediate step will come in handy in the next section.

Given $\phi_i\in\Cc(G)$ and $\bfv_i\in\scrV^\infty$ ($i=1,2$), recall from \autoref{subsec: integral form of induced rep} that for the vectors $\bff_i \coloneq \rmI(\phi_i, \bfv_i)\in \scrH$, one has the uniform decay for $g\in G$,
\begin{equation}\label{eq intm: first a priori bound}
    \modinn{\Pi(g) \bff_1, \bff_2} \ll e^{-\varrho_{\glie}\kappa(g)}\int_{H\cap BgB} \modinn{\pi(h)\bfv_1, \bfv_2}\dif h,
\end{equation}
where $B\Subset G$ is a compactum depending only on $\bff_1,\bff_2$. Up to enlarging $B$, we may assume it to be $K$-bi-invariant and symmetric.

\subsubsection*{(2') implies (1)}
The condition (2') implies the uniform decay for $g\in G$:
\begin{equation}\label{eq intm: a priori bound, in decay of red ind}
    \modinn{\Pi(g) \bff_1, \bff_2} \ll_{\varepsilon}  e^{-\varrho_{\glie}\kappa(g)} \int_{H\cap BgB} \bigexp{\varrho_{\glie/\hlie}\kappa_H(h) -\frac{1}{2}(1-\varepsilon)\varrho_{\glie}\kappa_H(h)}\dif h.
\end{equation}

\begin{lemma}\label{lem: uniform decay of int over H cap BgB, red ind}
    For any $B\Subset G$ and $\alpha\in\bbR$, we have the uniform estimate in $g\in G$:
    \begin{equation}\label{eq res: uniform decay of int over H cap BgB, in lem}
        \int_{H\cap BgB} \bigexp{\varrho_{\glie/\hlie}\kappa_H(h) + \alpha\varrho_{\glie}\kappa_H(h)}\dif h \ll \bigexp{(1+\alpha)\varrho_{\glie}\kappa_G(g)}.
    \end{equation}
\end{lemma}
\begin{proof}
    By \autoref{lem: cartan proj BgB}, there is a constant $r>0$ such that $\kappa(BgB)$ is contained in the $r$-neighborhood $\alie(\kappa(g),r)$ of $\kappa(g)$ for all $g\in G$.
    Since $H$ is reductive, one has
    \begin{equation*}
        H\cap BgB \subset \bigcup_{w\in \wt W_G} K_H \bigexp{\alie(w.\kappa(g),r)\cap \alie_H} K_H.
    \end{equation*}
    Denote by $X \coloneq \kappa(g)$. By $K_H A_H K_H$-integral formula (\autoref{lem: integral KAK}), the LHS of \eqref{eq res: uniform decay of int over H cap BgB, in lem} has the uniform upper bound
    \begin{align*}
        & \sum_{w\in \wt W_G} \int_{K_H \bigexp{\alie(wX,r)\cap \alie_H} K_H} \bigexp{\varrho_{\glie/\hlie}\kappa_H(h)+\alpha\varrho_{\glie}\kappa_H(h)} \dif h\\
        &\ll \sum_{w\in \wt W_G} \int_{\alie(wX, r)\cap \alie_H} \bigexp{\varrho_{\glie/\hlie}(Y)+\alpha\varrho_{\glie}(Y) + \varrho_{\hlie}(Y)} \dif Y\\
        &= \sum_{w\in \wt W_G} \int_{\alie(wX, r)\cap \alie_H} \bigexp{(1+\alpha)\varrho_{\glie}(Y)} \dif Y.
    \end{align*}
    By the uniform Lipschitz property and $\wt W_G$-invariance of $\varrho_{\glie}$ on $\alie$, there is a constant $c(r)>0$ such that $\norm{\varrho_{\glie}(Y) - \varrho_{\glie}(X)} \leq c(r)$ for all $Y\in\alie(\wt W_G.X,r)$.
    Since $\wt W_G$ is finite and the volume of $\alie(wX,r)$ is constant, the LHS of \eqref{eq res: uniform decay of int over H cap BgB, in lem} is uniformly bounded from above by a multiple of $\bigexp{(1+\alpha)\varrho_\glie(X)}$ over $g\in G$.
\end{proof}

By applying the lemma above to $\alpha=-(1-\varepsilon)/2$ and feeding back to \eqref{eq intm: a priori bound, in decay of red ind}, we obtain
$$\modinn{\Pi(g) \bff_1, \bff_2}\ll_{\varepsilon} \bigexp{-\frac{1}{2}(1-\varepsilon)\varrho_{\glie}\kappa_G(g)}, \quad \text{for all $g\in G$}.$$
Since this holds for a total subset of vectors $\bff_i$, we deduce that $\Pi$ is $G$-tempered.

\subsubsection*{(3) implies (1)}
We make a reduction by assuming $[H^\circ, H^\circ]=H$. Indeed, assume the statement holds for $H_0 \coloneq [H^\circ, H^\circ]$ so that $\Ind_{H_0}^G(\pi|_{H_0})$ is $G$-tempered.
Note that by induction in stages and by the inner tensor product formula \eqref{eq lem: inner tensor product formula},
\begin{equation*}
    \Ind_{H_0}^G(\pi|_{H_0}) \cong \Ind_H^G \Ind_{H_0}^{H}(\pi|_{H_0}) \cong \Ind_{H}^G(\pi\otimes \lambda_{H/H_0}).
\end{equation*}
But since $1_{H}\prec\lambda_{H/H_0}$, we get $\Ind_{H}^G\pi\prec \Ind_{H}^G(\pi\otimes \lambda_{H/H_0})$, whence $\Ind_H^G\pi$ is $G$-tempered.

Henceforth, we may assume $H=[H^\circ, H^\circ]$, \emph{i.e.} $H$ is connected semisimple. The same reasoning allows us to assume $G=[G^\circ,G^\circ]$.
Set $\bfv_1=\bfv_2$, $\phi_1=\phi_2$ in \eqref{eq intm: first a priori bound} and write $c_{\pi}(h)\coloneq \modinn{\pi(h)\bfv_1,\bfv_1}$ and $C_{\Pi}(g) \coloneq \modinn{\Pi(g)\bff_1,\bff_1}$.
Now \autoref{lem: totality of I vec, int form, induced rep} reduces to proving the following estimate.

\begin{lemma}
    $C_\Pi\in\rmL^{2+}(G)$ whenever $c_{\pi}e^{-\frac{1}{2}\varrho_{\glie/\hlie}\kappa_H(\cdot)}\in \rmL^{2+}(H)$. 
\end{lemma}
\begin{proof}\renewcommand{\qedsymbol}{}
    Fix $p>2$. By H\"older's inequality, we have
    \begin{align*}
        \left(\int_{H\cap BgB} c_{\pi}\right)^p\leq \left(\int_{H\cap BgB} e^{\frac{p}{2(p-1)}\varrho_{\glie/\hlie}\kappa_H(h)}\dif h\right)^{p-1} \int_{H\cap BgB} c^p_{\pi}(h)e^{-\frac{p}{2}\varrho_{\glie/\hlie}\kappa_H(h)} \dif h.
    \end{align*}
    Write 
    $$F(g) \coloneq \int_{H\cap BgB} e^{\frac{p}{2(p-1)}\varrho_{\glie/\hlie}\kappa_H(h)}\dif h, \qquad g\in G.$$
    Since $B$ is $K$-bi-invariant, the function $F$ is also $K$-bi-invariant.
    By \eqref{eq intm: first a priori bound} and Fubini,
    \begin{align*}
        & \int_G C^p_{\Pi} \dif g \ll \int_G e^{-p\varrho_{\glie}\kappa_G(g)} \left(\int_{H\cap BgB} c_{\pi}(h) \dif h\right)^p \dif g\\
        &\leq \int_{G}\int_{H\cap BgB} e^{-p\varrho_{\glie}\kappa_G(g)} \left[c_{\pi}(h)\,e^{-\frac{1}{2}\varrho_{\glie/\hlie}\kappa_H(h)}\right]^p F(g)^{p-1} \dif g \dif h\\
        &= \iint_{\substack{h\in H\\g\in G}} \indicator_{BgB}(h) \left[c_{\pi}(h)\,e^{-\frac{1}{2}\varrho_{\glie/\hlie}\kappa_H(h)}\right]^p   e^{-p\varrho_{\glie}\kappa_G(g)} F(g)^{p-1} \dif g \dif h\\
        &= \int_{H} \left[c_{\pi}(h)\,e^{-\frac{1}{2}\varrho_{\glie/\hlie}\kappa_H(h)}\right]^p \left(\int_{g\in BhB} e^{-p\varrho_{\glie}\kappa_G(g)} F(g)^{p-1}  \dif g\right) \dif h,
    \end{align*}
    where we have used $\indicator_{BgB}(h) = \indicator_{BhB}(g)$ by the symmetry of $B$.
    Now (3) states that the function $c_{\pi}e^{-\frac{1}{2}\varrho_{\glie/\hlie}\kappa_H}$ is $\rmL^p$ on $H$ (recalling $H=[H^\circ, H^\circ]$), so it suffices to show that the integral in $g$ is uniformly bounded as a function in $h$, \emph{i.e.} the following lemma.
\end{proof}

\begin{lemma}
    Let $p>2$. We have uniformly for $h\in H$ that
    \begin{equation*}
        \int_{g\in BhB} e^{-p\varrho_{\glie}\kappa_G(g)} F(g)^{p-1}  \dif g \ll 1.
    \end{equation*}
\end{lemma}
\begin{proof}
    Write $X\coloneq\kappa_H(h)\in\alie_H$. 
    Let the constant $r=r(B)$ be given by \autoref{lem: cartan proj BgB}.
    Then $g\in BhB$ implies $Y\coloneq\kappa(g) \in \alie(\wt W_G.X,r)$. Since the integrand on the LHS is $K$-bi-invariant, we deduce from \autoref{lem: integral KAK}
    \begin{equation}\label{eq intm: upper bound of int over BhB}
        \int_{g\in BhB} e^{-p\varrho_{\glie}\kappa_G(g)} F(g)^{p-1}  \dif g\leq \int_{\alie(\wt W_G.X, r)} e^{-(p-1)\varrho_{\glie}(Y)} F(\exp Y)^{p-1} \dif Y.
    \end{equation}
    Now $h_1\in H\cap BgB$ implies further $\kappa_H(h_1)\in \alie(\wt W_G.Y,r)$.
    Hence for all $Y\in \alie(\wt W_G.X, r)$, by applying \autoref{lem: integral KAK} to the definition of $F$, we get
    \begin{align*}
        & F(\exp Y) \leq \iiint_{K_H\times \alie_H \times K_H} \indicator_{\alie(\wt W_G.Y, r)}(X_1)\, e^{\frac{p}{2(p-1)}\varrho_{\glie/\hlie}(X_1)}  e^{\varrho_\hlie(X_1)}\dif k_1 \dif X_1 \dif k_2\\
        &= \int_{\alie_H\cap \alie(\wt W_G.Y,r)} \bigexp{\frac{p}{2(p-1)}\varrho_{\glie/\hlie}(X_1) + \varrho_\hlie(X_1)} \dif X_1.
    \end{align*}
    Since $p>2$ and since $\varrho_{\bullet}\geq 0$, we have
    \begin{equation*}
        \frac{p}{2(p-1)}\varrho_{\glie/\hlie}+ \varrho_\hlie = -\frac{p-2}{2(p-1)}\varrho_{\glie/\hlie} + \varrho_{\glie} \leq \varrho_{\glie} \quad \text{on $\alie_H$},
    \end{equation*}
    whence
    \begin{align*}
        e^{-\varrho_{\glie}(Y)} F(\exp Y) \leq \int_{\alie_H\cap \alie(\wt W_G.Y,r)} \bigexp{\varrho_{\glie}(X_1)-\varrho_{\glie}(Y)}\dif X_1 \ll 1,
    \end{align*}
    by the uniform Lipschitz property of $\varrho_{\glie}$ on $\alie$. Feeding back to \eqref{eq intm: upper bound of int over BhB}, we deduce that the integrand has a uniform upper bound for all $h\in H$.
\end{proof}

\subsection{Reductive induction: descending}\label{subsec: local product form, red ind}
It remains to prove (1) implies (2').

The idea is to apply the local product formula (\autoref{subsec: local product form}) to certain matrix coefficients of $\Pi$; formally $\Pi|_H \approx \lambda_{G/H}|_H\otimes \pi$.
Recall that this formula requires an equivariant local section for the reductive homogeneous space $G/H$, preferably smooth. It turns out that the analytic Luna slice theorem yields even stronger regularity.
\begin{lemma}[Local equivariant Nash section]\label{lem: smooth local eqvrt sec}
    Let $G$ be a real reductive group and $H<G$ be a reductive semialgebraic subgroup. There exists an $H$-invariant open semialgebraic neighborhood $\calU$ of $eH$ in $G/H$ and a Nash section $s\colon \calU\to G$ of $p_{G/H}\colon G\to G/H$, such that $s$ is $H$-equivariant in the sense that $s(hxH) = hs(xH)h^{-1}$.
\end{lemma}

We proceed to prove $(1)\Rightarrow (2')$ of \autoref{thm: tempered reductive induction}, admitting \autoref{lem: smooth local eqvrt sec} for now.

Let $\phi\in\Ccinfty(\calU)$ and $\bfv\in\scrV^\infty$. We define $\bff\colon p_{G/H}^{-1}(\calU)\to \scrV$ by
\begin{equation*}
    \bff(s(xH)h) \coloneq \phi(xH)\pi(h)^{-1}\bfv
\end{equation*}
and extend by 0 to $G$. Then $\bff\in \scrH^\infty$ by \autoref{lem: smooth vec in local prod form, induced rep}.
By \autoref{lem: local prod form, induced rep}, we have
\begin{equation*}
    \inn{\Pi(h)\bff,\bff} = \inn{\lambda_{G/H}(h)\phi, \phi}\inn{\pi(h)\bfv,\bfv},\qquad \text{for all $h\in H$.}
\end{equation*}

The asymptotic behavior of certain matrix coefficients of $\lambda_{G/H}|_H$ can be precised.
\begin{lemma}[{\cite[Thm~4.4]{benoist-kobayashi2015tempered}}]\label{lem: coefficient asymptotic of L2(G/H)|_H}
    For a nonnegative function $\phi\in\Cc(G/H)$ that is strictly positive near the identity, one has $\inn{\lambda_{G/H}(h)\phi, \phi} \gg_{\phi} e^{-\varrho_{\glie/\hlie}\kappa_H(h)}$ uniformly for $h\in H$.
\end{lemma}
We can choose $\phi\geq 0$ and strictly positive over a unit neighborhood. Then
\begin{equation*}
    \inn{\lambda_{G/H}(h)\phi, \phi} \gg \bigexp{-\varrho_{\glie/\hlie}\kappa_H(h)}, \qquad \text{uniformly for $h\in H$.}
\end{equation*}
Meanwhile, since $\Pi$ is $G$-tempered, we have the uniform decay for smooth vectors
\begin{equation*}
    \modinn{\Pi(h)\bff, \bff} \ll \Xi_0^G(h) \ll_{\varepsilon} \bigexp{-\frac{1-\varepsilon}{2}\varrho_{\glie}\kappa_H(h)}.
\end{equation*}
These force the uniform decay in $h\in H$:
\begin{equation*}
    \modinn{\pi(h)\bfv,\bfv} \ll_{\varepsilon} \bigexp{\varrho_{\glie/\hlie}\kappa_H(h) - \frac{1-\varepsilon}{2}\varrho_{\glie}\kappa_H(h)},
\end{equation*}
as claimed. This proves (1) implies (2').
It remains to prove \autoref{lem: smooth local eqvrt sec}.

\subsection{Equivariant local sections}\label{subsec: analytic luna slice}

\subsubsection*{Remarks on the exponential map}
To obtain an equivariant local smooth section, one may wonder the possibility of choosing a proper domain for the exponential map. Let $\glie = \hlie \oplus \qlie$ be the orthogonal decomposition under the trace form.
Assume that there exists an $\Ad(H)$-invariant unit neighborhood $D$ in $\qlie$, such that the map $X\mapsto \exp(X)H$ is a diffeomorphism from $D$ onto its image $\calU$ in $G/H$. Then
\begin{equation}\label{eq def: section from exp}
    s_{\rme}\colon \calU\longrightarrow G, \qquad s_{\rme}(\exp(X)H) = \exp X \quad (X\in D),
\end{equation}
defines an $H$-equivariant smooth local section as desired.
Thus it suffices to find such an invariant unit neighborhood $D\subset \qlie$.
For a symmetric subgroup $H<G$, it was noted by Rouvière \cite[2.2]{rouviere1986espaces} that one can take $D\coloneq \qlie \cap \frac{1}{2}D_{\pi}$ where
\begin{equation*}
    D_{\pi}\coloneq \setdef{X\in\glie: \norm{\Im \lambda}<\pi \text{ for all complex eigenvalues of $\ad X$ on $\glie$}}.
\end{equation*}
We do not know the existence of such a $D$ for general reductive subgroups though.

\subsubsection*{Analytic Luna slices}
We first prove \autoref{lem: smooth local eqvrt sec} in the algebraic setting.
The Luna slice theorem will provide the local equivariant section we need.
Henceforth, we will freely use the basic language of Nash manifolds and refer to \cite{sun2015almost} for details.

\begin{lemma}\label{lem: equivariant retract on to reductive subgroup}
    Let $\bfG$ be a reductive algebraic $\bbR$-group and $\bfH$ be a reductive algebraic $\bbR$-subgroup of $\bfG$. For open subgroups $G<\bfG(\bbR)$ and $H<G\cap \bfH(\bbR)$, there exists an $H$-bi-invariant open semialgebraic neighborhood $\wt \calU$ of $H$ in $G$ with $H$-bi-equivariant Nash retract $r\colon \wt \calU\to H$ so that
    \begin{equation*}
        r(h_1 x h_2) = h_1 r(x) h_2, \qquad \text{for all $x\in \wt \calU$, $h_1,h_2\in H$.}
    \end{equation*}
\end{lemma}
\begin{proof}
    First assume that $G=\bfG(\bbR)$, $H=\bfH(\bbR)$ for a pair of reductive algebraic $\bbR$-groups $\bfG>\bfH$.
    The reductive $\bbR$-group $\bfH\times \bfH$ acts rationally on the affine $\bbR$-variety $\bfG$ by 
    $$ (h_1, h_2).g = h_1gh_2^{-1}.$$
    The $(\bfH\times \bfH)$-orbit of the identity $e \in G$ equals $\bfH$ which is closed; the stabilizer equals the diagonal subgroup $\Delta\bfH$.
    Hence, by applying the analytic Luna slice theorem (see \cite[Thm~2.7, Property~(B)]{luna1975sur-certaines} and \cite[Thm~2.3.17]{aizenbud-gourevitch2009generalized}), we deduce that there is an open $H$-bi-invariant semialgebraic neighborhood $\wt \calU$ of the $\bbR$-orbit $H\subset G$ with an $H$-bi-equivariant Nash retract $r\colon \wt \calU\to H$. 

    More generally, let $G<\bfG(\bbR)$ and $H<G\cap \bfH(\bbR)$ be open subgroups.
    Let $\wt \calU', r'$ be given as above for $(\bfG(\bbR),\bfH(\bbR))$. 
    Set $\wt \calU\coloneq G \cap (r')^{-1}(H)$ which is an open semialgebraic subset in $\wt \calU'$, and $r\colon \wt \calU\to H$ to be the restriction of $r'$. Then $r$ is an $(H\times H)$-equivariant Nash retract from $\wt \calU$ to $H$.
\end{proof}

\begin{proof}[Proof of \autoref{lem: smooth local eqvrt sec}, algebraic case]
    Let $G, H$ be given as in \autoref{lem: equivariant retract on to reductive subgroup}, which supplies an $H$-bi-equivariant Nash retract $r\colon \wt \calU\to H$.
    Define $\calU\coloneq p(\wt \calU)$ which gives an open neighborhood of $eH$ in $G/H$, and define
    \begin{equation*}
        s\colon \calU\longrightarrow G, \qquad s(xH) = x r(x)^{-1}.
    \end{equation*}
    It follows from the $H$-bi-equivariance of $r$ that $s$ is well defined and $H$-equivariant as in $s(hxH) = hs(xH)h^{-1}$ for all $x\in \wt \calU$ and $h\in H$.
    Since $r$ is Nash, so is $s$.
\end{proof}

\begin{remark}
    As suggested above, the data of $s$ and $r$ are equivalent. Conversely, given a local equivariant section $s\colon \calU\to G$ with $s(eH)=e$, one can define the equivariant retract $r(x)\coloneq s(xH)^{-1} x$ for $x\in p_{G/H}^{-1}(\calU)$. The maps $s,r$ have the same regularity.
\end{remark}

\subsubsection*{Local Nash lifts}
To pass from the algebraic to the general case of \autoref{lem: smooth local eqvrt sec}, we need to perform a lift.
We begin by addressing the special case that $H$ is finite.

\begin{lemma}\label{lem: local eqvrt nash sec to finite nash cover}
    Let $G_0<\GL_n(\bbR)$ be a semialgebraic subgroup and $p\colon G\to G_0$ be a finite Nash cover.
    Then there exists a conjugation-invariant open semialgebraic unit neighborhood $\calV_0$ in $G_0$ and a Nash section $l\colon \calV_0\to G$ of $p$ with $l(e)=e$, which is $G$-equivariant in that $l(p(g)xp(g)^{-1}) = g l(x) g^{-1}$ for all $x\in \calV_0,\, g\in G$.
\end{lemma}
\begin{proof}
    Write $\norm{\cdot}_{\mathrm{sp}}$ for the spectral radius of a matrix.
    Define $\calV_0$ to be the identity component of the open semialgebraic subset $\setdef{g\in G_0: \norm{g-I_n}_{\mathrm{sp}}< 1/2}$.
    Clearly, $\calV_0$ is invariant by conjugation, and moreover the logarithm map
    \begin{equation*}
        \log_{G_0}\colon \calV_0\longrightarrow \glie_0 = \glie, \qquad \log_{G_0} g = - \sum_{n=1}^\infty \frac{1}{n} (I_n - g)^n,
    \end{equation*}
    is well defined and real-analytic on $\calV_0$. Now define 
    \begin{equation*}
        l\coloneq \exp_{G}\circ\log_{G_0} \colon \calV_0\longrightarrow G.
    \end{equation*}
    Clearly $l$ is a local analytic section of $p\colon G\to G_0$ with $l(e)=e$, and $l$ is conjugation-equivariant since both $\exp_G$ and $\log_{G_0}$ are so. We claim that $l$ is Nash. Since $p$ is Nash and $\calV_0$ is semialgebraic, the preimage $p^{-1}(\calV_0)$ is semialgebraic. But since $\calV_0$ is connected by design, we must have $l(\calV_0) = p^{-1}(\calV_0)^{\circ}$ which is semialgebraic as well. This implies $l$ equals the inverse of $p|_{l(\calV_0)}$ and is therefore Nash.
\end{proof}

Let $G_0>H_0$ be given as in the algebraic case and seen as reductive semialgebraic subgroups of $\GL_n(\bbR)$. 
As proven above, there exists a local $H_0$-equivariant Nash section $s_0\colon \calU_0 \to G_0$ for an $H_0$-invariant open semialgebraic unit neighborhood $\calU_0\subset G_0/H_0$.

\begin{proof}[Proof of \autoref{lem: smooth local eqvrt sec}, general case]
    Let $p\colon G\to G_0$ be a finite Nash cover and $H< p^{-1}(H_0)$ be an open subgroup. Then $p$ descends to a finite Nash cover
    \begin{equation*}
        q \colon G/H \longrightarrow G/p^{-1}(H_0) = G_0/H_0.
    \end{equation*}
    Let $\calV_0\subset G_0$ and $l\colon \calV_0\to G$ be given by \autoref{lem: local eqvrt nash sec to finite nash cover}. Then $\calU_1\coloneq s_0^{-1}(\calV_0)\subset \calU_0$ is an $H_0$-invariant open semialgebraic subset and the local Nash section $s_1\coloneq s_0|_{\calU_1}$ is $H_0$-equivariant, by the conjugation-invariance of $\calV_0$ and equivariance of $s_0$. Define
    \begin{equation*}
        l_1\colon \calU_1 \longrightarrow G/H, \qquad xH_0\longmapsto p_{G/H}\circ l\circ s_1(xH_0).
    \end{equation*}
    Since $q\circ p_{G/H} \circ l$ coincides with $p_{G_0/H_0}$ on the domain $\calV_0$, the map $l_1$ is a local Nash section of the finite cover $q$. 
    Moreover, $l_1$ is $H$-equivariant: $l_1(p(h)xH_0) = h.l_1(xH_0)$.
    Thus $\calU\coloneq l_1(\calU_1)$ is an open semialgebraic neighborhood of $eH$ in $G/H$ and $q|_{\calU}\colon \calU\to \calU_1$ is a Nash diffeomorphism. Finally, define $s \coloneq l\circ s_0 \circ q|_U \colon \calU\to G$.
    Then $s$ is a local $H$-equivariant Nash section of $p_{G/H}$.
\end{proof}

For concrete examples, Luna slices can often be made explicit.
We finish this part with an example of a local equivariant Nash section.
\begin{example}
    Let $G=\GL_n(\bbR)$ and let $H=\GL_k(\bbR)\times \GL_{n-k}(\bbR)$ be the stabilizer of the standard decomposition $\bbR^n = \bbR^k \oplus \bbR^{n-k}$.
    Then $G/H$ identifies with the space of ordered pairs of complementary subspaces of $\bbR^n$ of dimensions $k$ and $n-k$.
    Set
    $$ \calU\coloneq \setdef{(T,S)\in\Hom(\bbR^k,\bbR^{n-k})\times\Hom(\bbR^{n-k},\bbR^k):\det(I_k-ST)\ne 0}.$$
    By identifying $(T,S)$ with their graphs
    $\left(\setdef{(x,Tx):x\in\bbR^k},
    \setdef{(Sy,y):y\in\bbR^{n-k}}\right), $
    the open semialgebraic domain $\calU$ identifies with an
    $H$-invariant semialgebraic unit neighborhood in $G/H$.
    Given $(T,S)\in \calU$, we can define
    $$ s(T,S)\coloneq\begin{pmatrix} I_k & S\\ T & I_{n-k} \end{pmatrix} \in G. $$
    Then $s\colon \calU\to G$ is an $H$-equivariant local Nash section,
    and the map $r\colon p_{G/H}^{-1}(\calU) \to H$ with $r(x) = s(xH)^{-1} x$ gives an $H$-bi-equivariant Nash retract as in \autoref{lem: equivariant retract on to reductive subgroup}.

    In comparison, the construction \eqref{eq def: section from exp} yields the following equivariant local Nash section on a smaller domain, despite being constructed from the exponential map:
    \begin{equation*}
        s_{\rme}(T,S) = s(T,S) \begin{pmatrix}
            (I_k - ST)^{-1/2} & 0 \\ 0 & (I_{n-k} - TS)^{-1/2}
        \end{pmatrix}.
    \end{equation*}
\end{example}


    \section{An oscillatory domination principle}\label{sec: osc dom pple}

Now we begin to study the matrix coefficients on nonreductive groups. 
Here is the main theorem of this section, which will be a crucial ingredient in the proof of LTD.

\begin{theorem}[Oscillatory domination principle]\label{thm: domination osc rep, general LU}
    Let $L\ltimes U$ be an almost algebraic Lie group with its Levi decomposition and fix a Cartan decomposition $L=KA K$.
    Let $(\rho, \scrH)$ be an irreducible unitary representation of $U$ such that the class $[\rho]\in \wh{U}$ is $L$-invariant. 
    
    Then there exists a double central cover $\wt L\to L$ and a unitary representation $(\omega, \scrH)$ of the cover group $\wt L\ltimes U$ extending $\rho$, which admits an $\wt L$-smooth unit vector $\bfv_0\in\scrH$ satisfying
    \begin{itemize}
        \item {[$K$-eigenvector]} $\bbC\bfv_0$ is a $\wt K$-invariant line, where $\wt K$ is the preimage of $K$;
        \item {[$L$-domination]} $\modinn{\omega(lu)\bfv_0, \bfv_0} \leq \modinn{\omega(l)\bfv_0, \bfv_0}$ for all $l\in \wt L$ and $u\in U$;
        \item {[$A$-positivity]} $\inn{\omega(a)\bfv_0, \bfv_0} >0$ for all $a\in A$.
    \end{itemize}
\end{theorem}

Recall from \autoref{subsec: almost alg lie gps} that the $L$-invariance of $[\rho]$ gives rise to a projective unitary representation $([\omega],\scrH)$ of $L\ltimes U$ extending $\rho$. 
The fact that $[\omega]$ lifts to a genuine unitary representation of a double central cover is known, \emph{cf.}~Angelopoulos \cite{angelopoulos1973on-unitary}.

The content of the oscillatory domination principle is that such an extension admits a distinguished gaussian-like vector satisfying the domination and positivity properties.
Our proof draws inspiration from Angelopoulos \cite{angelopoulos1973on-unitary} and proceeds in three reductions:
\begin{itemize}
    \item First reduce to the case where the center $Z$ of $U$ is 1-dimensional.
    \item Case I: $\zlie=[\ulie,\ulie]$. Then $U$ is a Heisenberg group, and the statement follows from a direct computation of the oscillator representation of the metaplectic group.
    \item Case II: otherwise. Then we will realize $\rho$ as an induced representation from a proper subgroup and argue by induction on $\dim U$.
\end{itemize}
As the strategy suggests, the proof essentially reduces the statement to the oscillator representations. We will begin with the computation for this class of examples.

\subsection{The oscillator representation}\label{subsec: the osc rep}
We present the $(2n+1)$-dimensional real Heisenberg group $\rmH_{2n+1}(\bbR)=\bbR^n\oplus \bbR^n \oplus \bbR$ by
\begin{equation*} 
(x, y, z) \cdot (x', y', z') = \left(x + x', y + y', z + z' + \frac{1}{2}(x \cdot y'-y\cdot x')\right).
\end{equation*}

Let $(\rho, \rmL^2(\bbR^n))$ be the Stone--von Neumann representation of $\rmH_{2n+1}(\bbR)$ with the central character $\rho(0, 0, z) = e^{2\pi i z}$. In the Schrödinger realization, the action is given by:
\begin{equation}\label{eq def: schrodinger rep}
    [\rho(x,y,z) f](t) = e^{2\pi i(z+x\cdot t - \frac{1}{2}x\cdot y)} f(t-y).
\end{equation}
The symplectic group $\Sp_{2n}(\bbR)$ acts by automorphisms on $\rmH_{2n+1}(\bbR)$ via 
$$ s.(x,y,z) = (s.(x,y),z),$$
which is trivial on the center of $\rmH_{2n+1}(\bbR)$.
As remarked above, this gives rise to a projective unitary representation of $\Sp_{2n}(\bbR)$ on $\rmL^2(\bbR^n)$, which lifts to a unitary representation of the metaplectic cover $\Mp_{2n}(\bbR)\ltimes \rmH_{2n+1}(\bbR)$.
For a detailed account of this representation, we refer to \cite[Ch 4]{folland1989harmonic}.

For special elements in the group, the action admits a clean formula.
Let $A$ be the Cartan subspace consisting of $\diag(a_1,\dots, a_n, a_1^{-1}, \dots, a_n^{-1})$ with $a_1, \dots, a_n >0 $.
Then it follows from \cite[Thm~4.51, p.~191]{folland1989harmonic} that the oscillator action is given by
\begin{equation*}
    \omega(a)f(t_1,\dots,t_n) = (a_1\dots a_n)^{\frac{1}{2}} f(a_1 t_1, \dots, a_n t_n),
\end{equation*}
for all $a\in A$ and $f\in \rmL^2(\bbR^n)$.

The maximal compact subgroup $K < \Sp_{2n}(\bbR)$ consists of  $k_{A,B}=\begin{pmatrix} A & -B \\ B & A \end{pmatrix}$ with $A - iB \in \Ulie_n$, yielding the standard identification $K= \Ulie_n$.
The preimage $\wt \rmU_n$ of $K$ in $\Mp_{2n}(\bbR)$ is a double cover with
\begin{equation*}
    \wt \rmU_n \cong \setdef{(k_{A,B},z)\in \rmU_n \times \bbT: z^2 = \det(A-iB)}.
\end{equation*}
Then the standard gaussian $\psi_0(t) = e^{-\pi\norm{t}^2}$ is a $\wt \rmU_n$-eigenvector: under the above identification, one has
\begin{equation*}
    \omega(k_{A,B},z) \psi_0 = z\psi_0, \qquad \forall (k_{A,B},z)\in \wt \rmU_n,
\end{equation*}
see \cite[Prop~4.39]{folland1989harmonic}.
Moreover, $\psi_0$ is a smooth vector since any derivative under the group representation remains an $\rmL^2$-function, \emph{cf.}~\cite[Thm~4.45]{folland1989harmonic}.
The $A$-positivity follows from the fact that the $\omega(A)$-action preserves positive functions.
It remains to prove the domination property.

\begin{lemma}\label{lem: domination osc rep on Spn Hn}
    For all $m\in \Mp_{2n}(\bbR)$ and $u\in\rmH_{2n+1}(\bbR)$, we have $$\Modofinner{\omega(mu)\psi_0, \psi_0} \leq \Modofinner{\omega(m)\psi_0,\psi_0}.$$
\end{lemma}
\begin{proof}
    By $\Mp_{2n}(\bbR)=\wt \rmU_n A \wt \rmU_n$ and the fact that $\psi_0$ is a $\wt \rmU_n$-eigenvector,
    it suffices to prove domination for $a\in A$ and $u=(x,y,z)\in \rmH_{2n+1}(\bbR)$. By the positivity of $\psi_0$, we have $\norm{\rho(x,y,z)\psi_0}=\rho(0,y,0)\psi_0$, whence
    $$ \modinn{\omega(au)\psi_0, \psi_0} \leq \inn{\omega(a)\rho(0,y,0)\psi_0, \psi_0}.$$
    The unitary Fourier transform $\calF$ fixes $\psi_0$ and conjugates $\omega(a), \rho(0,y,0)$ respectively to $\omega(a^{-1}), \rho(-y, 0, 0)$. By the Parseval identity, we get from $\psi_0>0$ that
    \begin{align*}
        &\inn{\omega(a)\rho(0,y,0)\psi_0, \psi_0}  = \inn{\calF\omega(a)\rho(0,y,0)\psi_0, \calF\psi_0} \\
        &= \inn{\omega(a^{-1}) \rho(-y,0,0)\psi_0, \psi_0}\leq \inn{\omega(a)\psi_0, \psi_0},
    \end{align*}
    which yields $\modinn{\omega(au)\psi_0, \psi_0} \leq \inn{\omega(a)\psi_0, \psi_0}$.
\end{proof}

\begin{lemma}\label{lem: osc dom for osc rep}
    \autoref{thm: domination osc rep, general LU} holds for the group $\Sp_{2n}(\bbR)\ltimes \rmH_{2n+1}(\bbR)$ and any Stone--von Neumann class $[\rho]$ in the unitary dual of $\rmH_{2n+1}(\bbR)$.
\end{lemma}
\begin{proof}
    A Stone--von Neumann class of $\rmH_{2n+1}(\bbR)$ is determined by its central character. Up to precomposing an automorphism of $\rmH_{2n+1}(\bbR)$ of the form
    \begin{equation*}
        (x,y,z)\mapsto (\alpha x, \alpha y, \alpha^2 z), \qquad \alpha>0
    \end{equation*}
    and complex conjugation, we can always conjugate $\rho$ to have central character $(0,0,z)\mapsto e^{2\pi i z}$, reducing the statement to what has been proven above.
\end{proof}

\subsection{Reduction to a 1-dimensional center}
Now we begin the main body of the proof of \autoref{thm: domination osc rep, general LU}.

If $\rho$ is a character, then it extends by $\omega(lu)=\rho(u)$ to a character of $LU$. We may thus assume that $U$ is not abelian.
Since $U$ is unipotent, the center $Z$ of $U$ is simply connected and has positive dimension; under an irreducible representation $\rho$, it must act by some character.
If the central character is trivial, then we can pass from $U$ to $U/Z$ and from $L\ltimes U$ to $L\ltimes (U/Z)$ with the same $\rho$.
Otherwise, since $L$ stabilizes $[\rho]$, it also stabilizes $\ker(\rho|_Z)$ and its identity component $\ker(\rho|_Z)^\circ$; the later is a connected algebraic subgroup of codimension 1 in $Z$.
Thus we may pass from $U$ to $U/\ker(\rho|_Z)^{\circ}$ and from $L\ltimes U$ to $L\ltimes (U/\ker(\rho|_Z)^{\circ})$. After finitely many times of reduction, one may assume that $\dim Z=1$ and the central character $\rho|_Z$ is nontrivial.

In the central descending series of $\ulie=\Lie(U)$, the last nonzero ideal is central and hence contained in $\zlie=\Lie(Z)$, forcing it to coincide with $\zlie$ as $\dim\zlie=1$.
Let $\wlie$ be the second-to-the-last one in the central descending series, so that $\zlie=[\wlie,\ulie]$. Since we have ruled out the trivial case $\ulie=\zlie$, we have either $[\ulie, \ulie] = \zlie$ or $[\ulie, \ulie] \supset \wlie$, by distinguishing the position of $[\ulie,\ulie]$ in the central descending series.
In the following, we discuss these two cases separately.

\subsection{Case I: nilpotency class 2}
In this part, consider the case $[\ulie, \ulie] = \zlie$.
The structure of $\ulie$ is characterized by a symplectic form $(\ulie/\zlie) \times (\ulie/\zlie) \to \zlie$.
Thus $U$ is isomorphic to a real Heisenberg group $\rmH_{2n+1}(\bbR)$. Since $(\rho,\scrH)$ has nontrivial central character by the reduction hypothesis, it must be equivalent to a Stone--von Neumann representation.

Since $L$ stabilizes $[\rho]$, it must lie in the group $\Aut_{Z}(U)$ of automorphisms of $U$ which act trivially on the center $Z$. As algebraic groups one has $\Aut_Z(U)\cong \Sp_{2n}(\bbR)\ltimes (\bbR^{2n})^*$.
Since $L$ is reductive, the natural map $L\to \Aut_Z(U)$ factors through a real algebraic morphism $\alpha\colon L\to \Sp_{2n}(\bbR)$ to a Levi.
Regarding $\Sp_{2n}(\bbR)\ltimes U$ as an algebraic subgroup of $\Aut_Z(U)\ltimes U$, consider the metaplectic cover $\Mp_{2n}(\bbR)\ltimes U$ and let $(\omega_0, \scrH)$ be the oscillator representation of $\Mp_{2n}(\bbR)\ltimes U$ extending $\rho$.

Now the projective representation $[\omega]$ of $LU$ extending $\rho$ as in \eqref{eq def: proj uni rep [omega]} is equivalent to the pullback of $[\omega_0]$ from $\Sp_{2n}(\bbR)\ltimes U$.
Hence, if we let $\wt L\to L$ be the pullback of the central double cover $\Mp_{2n}(\bbR)\to \Sp_{2n}(\bbR)$ along $\alpha$, then the oscillator representation $\omega_0$ pulls back to a unitary representation $\omega$ of $\wt L\ltimes U$ extending $\rho$; formally, $\omega = \omega_0\circ\wt\alpha$.

\begin{equation*}
\begin{tikzcd}[row sep=small, column sep=normal]
    \widetilde{L} \arrow[r, "\widetilde{\alpha}"] \arrow[d]
    & \operatorname{Mp}(2n,\mathbb{R}) \arrow[d] \\
    L \arrow[r, "\alpha"]
    & \operatorname{Sp}(2n,\mathbb{R})
\end{tikzcd}
\end{equation*}

Write $\wt K$ for the preimage of $K$ and write $A$ for the Cartan subspace of $\wt L$ lifting $A$, by abusing the notation.
Since $\wt\alpha(\wt L)\subset \Mp_{2n}(\bbR)$ is reductive, there exists a compatible Cartan decomposition $\Mp_{2n}(\bbR) = K_M A_M K_M$ with $K_M \supset \wt \alpha(\wt K)$ and $A_M \supset \wt\alpha(A)$.
By \autoref{lem: osc dom for osc rep}, there is a nonzero $\Mp_{2n}(\bbR)$-smooth $K_M$-eigenvector $\bfv_0$ with the $\Mp_{2n}(\bbR)$-domination property and $ A_M$-positivity. 
Thus the same properties hold for the representation $\omega$ and the Cartan decomposition $\wt L = \wt K A \wt K$. This concludes the proof in the case $[\ulie,\ulie]=\zlie$.

\subsection{Case II: nilpotency class at least 3, normalization}
Consider the case $[\ulie, \ulie] 
\supset \wlie$. 
In this part, we use the algebraic structures imposed by the reduction hypothesis to study the imprimitivity structure of the $U$-representation $\rho$; in the next part, we develop a recurrence argument.

We begin with a few observations on the Lie algebras.
Let $\vlie$ be the centralizer of $\wlie$ in $\ulie$. 
Since $[\wlie,\ulie]=\zlie$ is central in $\ulie$, the Jacobi identity implies $[\wlie, [\ulie, \ulie]] = 0$, whence $\vlie\supset [\ulie,\ulie]$ and $[\wlie,\wlie]=0$.
We obtain the following sequence of decreasing ideals
\begin{equation}\label{eq def: decresing ideals}
     \ulie \supset \vlie \supset [\ulie, \ulie] \supset \wlie \supset \zlie,
\end{equation}
with last two terms abelian.
Since all these ideals are invariant under automorphisms of $\ulie$, they are $L$-stable.
By the reductivity of $L$, there exists an $L$-invariant complement $\wlie_0\oplus \zlie = \wlie$.
The associated analytic subgroups $V,W,W_0, Z$ are thus $L$-invariant.

\begin{lemma}\label{lem: simple transitive action on complement of z in w}
    The map $\phi\colon \ulie/\vlie \to \Hom(\wlie_0, \zlie)$ defined by $\phi_X(Y) = [X,Y]$ for $X \in \ulie/\vlie$ and $Y\in \wlie_0$ is a linear isomorphism.
    As a result, the action of $U/V$ on the set of complementary subspaces of $\zlie$ in $\wlie$ is simply transitive.
\end{lemma}
\begin{proof}
    The linear map $\phi$ is well defined since $\vlie$ centralizes $\wlie$ and $[\ulie, \wlie] =\zlie$; $\phi$ is injective since the centralizer of $\wlie$ is $\vlie$; $\phi$ is surjective since the centralizer of $\ulie/\vlie$ in $\wlie$ is $\zlie$. Hence $\phi$ is a linear isomorphism. The second statement follows from the fact that $U/V = \exp(\ulie/\vlie)$ is a vector group.
\end{proof}

Next we move to representations.
We first realize $\rho$ by an induction from $V$ and classify when two such inductions are equivalent.
\begin{lemma}
    There exists an irreducible unitary representation $\sigma$ of $V$ with $\rho \cong \Ind_V^U\sigma$ and $\sigma|_Z = \rho|_Z$. Moreover, for an irreducible unitary representation $\sigma'$ of $V$, we have $\Ind_V^U \sigma' \cong \rho$ iff $\sigma'\cong\sigma\circ \Ad(u)$ for some $u\in U$.
\end{lemma}
\begin{proof}
    With \autoref{lem: simple transitive action on complement of z in w}, Mackey's theorem (\cite[Thm~8.4]{mackey1958unitary}) applied to the normal subgroup $W\lhd U$ implies that $\rho|_W$ lives on the $U$-orbit consisting of characters of $W$ extending $\rho|_Z$ and $V$ is the stabilizer of every single class in this orbit. Hence $\rho \cong \Ind_V^U\sigma$ for some irreducible unitary representation $\sigma$ of $V$ extending $\rho|_Z$.

    Now applying Mackey to $V\lhd U$ shows $\Ind_V^U \sigma\cong \Ind_V^U \sigma'$ iff $[\sigma]$ and $[\sigma']$ lie in the same $U$-orbit in $\wh{V}$, \emph{i.e.} $[\sigma']\cong [\sigma\circ\Ad(u)]$ for some $u\in U$.
\end{proof}

Furthermore, using the simple transitivity of $U/V$ on the affine space of complements of $\zlie$ in $\wlie$, we can choose a convenient representative.
\begin{lemma}\label{lem: rechoose sigma on V, with invariant kernel}
    There exists $u_0\in U$, such that $W_0$ lies in the kernel of $\sigma_0\coloneq \sigma\circ\Ad(u_0)$.
\end{lemma}
\begin{proof}
    Note that $Z(\vlie)\supset\wlie$, so $\wlie_1\coloneq\ker(\dif\sigma|_{\wlie})$ is a complementary subspace of $\zlie$ in $\wlie$. By \autoref{lem: simple transitive action on complement of z in w}, we can always find $u_0\in U$ with $\Ad(u_0) \wlie_0 = \wlie_1$.
\end{proof}

Finally, we verify that the normalized induced representation $(\sigma_0, \scrV_0)$ remains $L$-invariant.
Note that $\ker(\sigma_0|_W)^{\circ}=W_0$ is $L$-invariant.

\begin{lemma}
    $L$ stabilizes $[\sigma_0]\in \wh{V}$.
\end{lemma}
\begin{proof}
    Given $l\in L$, as $\Ind_V^U(\sigma_0\circ \Ad(l))\cong \rho\circ \Ad(l)\cong \rho$, we have $\sigma_0\circ \Ad(l) \cong \sigma_0 \circ \Ad(u)$ for some $u\in U$. Since $W$ is $LU$-invariant, the two representations have the same kernel in $W$, whence $W_0 = \Ad(u)W_0$. \autoref{lem: simple transitive action on complement of z in w} yields $u\in V$, whence $\sigma_0\circ \Ad(l) \cong \sigma_0$.
\end{proof}

We may thus assume $(\rho, \scrH)=\Ind_V^U(\sigma_0, \scrV_0)$ up to unitary equivalence.

\subsection{Case II: nilpotency class at least 3, estimation}
As an analytic subgroup of a real unipotent group, $V<U$ is an algebraic subgroup.
Since $\dim V<\dim U$, the induction hypothesis implies that \autoref{thm: domination osc rep, general LU} holds for the almost algebraic Lie group $H \coloneq L\ltimes V$ and the $L$-invariant class $[\sigma_0]\in \wh{V}$. 
Then we get a double central cover homomorphism $\wt L\to L$ and a unitary representation $(\omega_0, \scrV_0)$ of $\wt H\coloneq\wt L\ltimes V$ extending $\sigma_0$, together with a unit $\wt L$-smooth $\wt K$-eigenvector $\bfv_0$ with the $L$-domination property and $A$-positivity.

As before, write $\wt K$ the preimage of $K$ and write $A$ for the Cartan subspace of $\wt L$ lifting $A$, by abusing the notation.

\subsubsection*{Step 1. Realize the induced representation}
The normalization $(\rho, \scrH)=\Ind_V^U(\sigma_0, \scrV_0)$ allows nice description of the $LU$-action.
A typical element of $\scrH$ is a measurable function $\xi\colon U\to \scrV_0$ with $\xi(uv) = \sigma_0(v)^{-1}.\xi(u)$ and
$$ \Norm{\xi}^2 = \int_{U/V} \Norm{\xi(u)}^2 \dif(uV) < \infty.$$
The $\omega$-action of $\wt L$ is thus given by
    \begin{equation*}
        [\omega(l)\xi] (u) = \omega_0(l).\xi(l^{-1}.u) \norm{\det(l|_{\ulie/\vlie})}^{-\frac{1}{2}}, \qquad \text{for $u\in U$.}
    \end{equation*}

Denote by $(\lambda_{U/V}, \rmL^2(U/V))$ the Koopman representation associated with the adjoint action $\wt L\to L\to \GL(\ulie/\vlie)$. Then $\omega$ is equivalent to the tensor product $\lambda_{U/V} \otimes \omega_0$ as unitary representations of $\wt L$.

Let $\vlie_0$ be an $L$-invariant complement of $\vlie$ in $\ulie$, which exists by the reductivity of $L$. The exponential map $\exp\colon \vlie_0 \to U/V$ is an $L$-equivariant diffeomorphism, which intertwines the left translation by $U$ on the vector group $U/V$ with affine translation on $\vlie_0$.
We obtain an $\wt L$-equivariant isomorphism of Hilbert spaces
$ \scrH \cong \rmL^2(\vlie_0) \otimes \scrV_0$,
under which the $U$-action on any $\xi\in\rmL^2(\vlie_0; \scrV_0)$ can be written as
\begin{equation*}
    [\omega(u)\xi](X) = \sigma_0(c(u, X)).\xi(u^{-1}.X)
\end{equation*}
for some continuous cocycle $c\colon U\times \vlie_0 \to V$.

\subsubsection*{Step 2. Choose the gaussian vector}
Since $L$ is reductive, there is a $K$-invariant inner product on $\vlie_0$ such that $A$ is diagonalized under some orthonormal basis, thereby identifying $\vlie_0$ with a standard Euclidean space $\bbR^m$. Let $\psi_0$ be the normalized gaussian in $\rmL^2(\vlie_0)$ therein, and define the nonzero vector
\begin{equation*}
    \xi_0 \coloneq \psi_0 \otimes \bfv_0 \in \scrH.
\end{equation*}
Since both $\psi_0$ and $\bfv_0$ are $\wt K$-eigenvectors, so is $\xi_0$. The $A$-positivity is straightforward:
\begin{equation*}
    \inn{\omega(a)\xi_0, \xi_0} = \inn{\lambda_{\vlie_0}(a)\psi_0, \psi_0} \inn{\omega_0(a)\bfv_0, \bfv_0} >0, \qquad \text{for all $a\in A$.}
\end{equation*}

For $\wt L$-smoothness, given any differential operator $D\in \frakU(\llie)$, we need to verify that $\omega(D)\xi_0$ lies in $\scrH$. Indeed, by the expression of $\omega$, one can write $\omega(D)\xi_0$ as a finite sum of $\psi_j\otimes \bfv_j$, where each $\psi_j$ is a derivative of $\psi_0$ and $\bfv_j$ is a derivative of $\bfv_0$. But we know $\psi_j \in \rmL^2(\vlie_0)$ since $\psi_0$ is gaussian, and we have $\bfv_j\in\scrV_0$ by the $\wt L$-smoothness of $\bfv_0$ (induction hypothesis). Hence $\omega(D)\xi_0\in\scrH$. We deduce that $\xi_0$ is $\wt L$-smooth.

\subsubsection*{Step 3. Estimate the coefficient}
For $a\in A$ and $u\in U$, we have
\begin{align*}
    & \inn{\omega(au)\xi_0, \xi_0} = \inn{\omega(u)\xi_0, \omega(a)^{-1}\xi_0}\\
    &= \int_{\vlie_0} \inn{\sigma_0(c(u,X)).\xi_0(u^{-1}.X), \omega_0(a)^{-1}.\xi_0(a.X)} \det(a|_{\vlie_0})^{\frac{1}{2}} \dif X\\
    &= \int_{\vlie_0} \inn{\sigma_0(c(u,X))\bfv_0, \omega_0(a)^{-1}\bfv_0} \psi_0(u^{-1}.X) \overline{\psi_0(a.X)} \det(a|_{\vlie_0})^{\frac{1}{2}} \dif X.
\end{align*}
By the induction hypothesis, the domination property for $\bfv_0$ yields
\begin{equation*}
    \modinn{\sigma_0(c(u,X))\bfv_0, \omega_0(a)^{-1}\bfv_0}\leq \inn{\omega_0(a)\bfv_0, \bfv_0}.
\end{equation*}
Exactly as in the proof of \autoref{lem: domination osc rep on Spn Hn}, positivity of the gaussian $\psi_0$ and invariance under unitary Fourier transform imply
\begin{equation*}
    \int_{\vlie_0} \norm{\psi_0(u^{-1}.X) \psi_0(a.X)} \ \dif X \leq \int_{\vlie_0} \psi_0(X)\psi_0(a.X)  \dif X.
\end{equation*}
Hence, for all $a\in A$, $u\in U$, we deduce
\begin{align*}
    \modinn{\omega(au)\xi_0, \xi_0} \leq \inn{\omega_0(a)\bfv_0, \bfv_0} \int_{\vlie_0}\psi_0(X)\psi_0(a.X) \det(a|_{\vlie_0})^{\frac{1}{2}} \dif X = \inn{\omega(a)\xi_0, \xi_0},
\end{align*}
completing the recurrence argument.\qed

    \section{LTD via Mackey analysis}\label{sec: LTD}

In this section, we use the ingredients developed in previous sections to prove the Levi-domination principle (\autoref{mythm: levi-domination principle}), which we restate equivalently as follows.

\begin{theorem}\label{thm: LTD, all LU}
    Every almost algebraic Lie group $G=L\ltimes U$ has the LTD property.
\end{theorem}

Let us begin with a proof of LTD in the case $L\cong \SL_2(\bbR)$ which also sheds light on the general strategy.
\begin{lemma}\label{lem: LTD for SL2 Levi}
    If $L\cong \SL_2(\bbR)$, then $G=L\ltimes U$ has LTD.
\end{lemma}
\begin{proof}
    We apply Mackey analysis (\autoref{lem: mackey for alg lie gps}) to the normal subgroup $U\lhd G$ and an irreducible unitary representation $\Pi$ of $G$ which is $L$-tempered. There exists $[\rho]\in\wh{U}$ such that $\Pi\cong \Ind_{SU}^{LU}(\omega\otimes \sigma)$, where $S=\Stab_{L}([\rho])$, $[\omega]$ is the projective extension of $\rho$ to $SU$, and $\sigma$ is some cocycle unitary representation of $S$.
    
    Every proper semialgebraic subgroup of $\SL_2(\bbR)$ is amenable. If $S\ne L$, then $\Pi$ is induced from the amenable subgroup $SU$ and hence is $G$-tempered and $\Xi_0$-dominated.

    If $S=L$, then $\Pi\cong \omega\otimes \sigma$.
    By the oscillatory domination principle (\autoref{thm: domination osc rep, general LU}), there is a unit $K_L$-eigenvector $\bfv_0\in \scrV_{\rho}$ with the $L$-domination property.
    Since $K_L$ is abelian, there exists a unit $K$-eigenvector $\bfw_0\in\scrV_{\sigma}$. Then for any $l\in L, u\in U$,
    \begin{align*}
        & \modinn{\Pi(lu)\bfv_0\otimes \bfw_0, \bfv_0\otimes \bfw_0} = \modinn{\omega(lu)\bfv_0, \bfv_0} \modinn{\sigma(l)\bfw_0, \bfw_0}\\
        & \leq \modinn{\omega(l)\bfv_0, \bfv_0} \modinn{\sigma(l)\bfw_0, \bfw_0} = \modinn{\Pi(l)\bfv_0\otimes \bfw_0, \bfv_0\otimes \bfw_0}.
    \end{align*}
    Since $\Pi$ is $L$-tempered, the RHS is dominated by $\Xi_0^L(l)=\Xi_0^G(l)$. As $\Pi$ is irreducible, we conclude by \autoref{thm: tempered decay / domination by Xi, equiv def} $(e')$.
\end{proof}

\subsection{Proof strategy: induction on the Levi}
We proceed to prove \autoref{thm: LTD, all LU} by induction on $\dim L$.
If $G$ is amenable, the statement is trivially true since $\Xi_0^G\equiv 1$.
Thanks to the permanence property of LTD (\autoref{lem: LTD permanence}), up to replacing $L$ by $[L^\circ,L^\circ]$, we may assume that the Levi factor $L$ is connected and semisimple in the rest of the proof.

Let $\Pi$ be an irreducible unitary representation of $G=L\ltimes U$ which is $L$-tempered.
By Mackey analysis (\autoref{lem: mackey for alg lie gps}), there exist $[\rho]\in\wh{U}$ and an irreducible cocycle unitary representation $\sigma$ of the semialgebraic subgroup $S\coloneq \Stab_{L}([\rho])$ such that 
\begin{equation*}
    \Pi\cong \Ind_{SU}^{LU}\pi, \qquad \pi\coloneq \omega\otimes \sigma,
\end{equation*}
where $[\omega]$ is the projective extension of $\rho$ to $SU$.
Then we distinguish three cases according to the position of $S$ in $L$:
\begin{enumerate}[label=(\alph*)]
    \item If $S=L$, then we apply the oscillatory domination principle (\autoref{thm: domination osc rep, general LU}).
    \item If $S$ is contained in a proper parabolic subgroup $Q$ of $L$, then we view $\Pi$ as induced from a representation $\pi_1$ of the intermediate group $QU=L_Q\ltimes (U_Q U)$. By BK($L\Rightarrow Q$) we know $\pi_1$ is $L_Q$-tempered, and by the induction hypothesis we can dominate $\pi_1$ over $QU$, which we then induce to $LU$.
    \item If neither (a) nor (b) happens, then $S$ is a reductive semialgebraic subgroup. Restricting to Levi, we obtain a tempered unitary induction from $S$ to $L$. Then \autoref{thm: tempered reductive induction} gives the uniform decay of $\pi$ over $S$. By the oscillatory domination principle (\autoref{thm: domination osc rep, general LU}), the uniform decay extends to $SU$. Then inducing the uniform decay from $SU$ to $LU$ will imply the desired domination of $\Pi$.
\end{enumerate}

If $S=L$, then we apply \autoref{thm: domination osc rep, general LU} and the same reasoning as in the proof of \autoref{lem: LTD for SL2 Levi} shows that $\Pi$ is $\Xi^G_0$-dominated. This resolves case (a).

Henceforth, we may assume that the semialgebraic subgroup $S<L$ is proper.
Since $L$ is connected, we have $\dim S< \dim L$.

\subsection{Case (b): $S$ inside a parabolic}
Let $Q$ be a maximal proper parabolic subgroup of $L$ which contains $S$ and let $Q=L_Q U_Q$ be its Levi decomposition.
For $\pi_1 \coloneq \Ind_{SU}^{QU}\pi$, induction in stages yields $$\Pi \cong \Ind_{QU}^{LU}\pi_1.$$
Since $\Pi|_L \cong \Ind_Q^L(\pi_1|_Q)$ is $L$-tempered by assumption, we deduce from BK($L\Rightarrow Q$) (\autoref{lem: BK G to Q}) that $\pi_1$ is $L_Q$-tempered.

The almost algebraic Lie group $QU \cong L_Q\ltimes (U_Q U)$ have strictly smaller Levi factor: $\dim L_Q < \dim L$. By the induction hypothesis, the group $QU$ has LTD.
Hence we further deduce that $\pi_1$ is $\Xi_0^{QU}\!$-dominated, or equivalently $(QU)/(PU)$-dominated, where $P$ is a minimal parabolic subgroup of $L$ contained in $Q$.
Inducing the domination from $QU$ to $LU$ (\autoref{lem: induce domination by G-spaces}), we deduce that $\Pi\cong\Ind_{QU}^{LU}\pi_1$ is $(LU)/(PU)$-dominated and hence $\Xi_0^{G}$-dominated (\autoref{thm: tempered decay / domination by Xi, equiv def}), thereby concluding case (b).

\subsection{Case (c): $S$ reductive}
If neither (a) nor (b) occurs, then $S$ is a proper reductive semialgebraic subgroup of $L$, \emph{cf.}~\cite[\S VIII.10, pp.~159--162]{bourbaki2005lie-groups7to9}.
We continue the notation of \autoref{sec: red ind} by choosing compatible Cartan decomposition $S=K_S A_S K_S$ and $L=K_L A_L K_L$ with $K_S < K_L$ and $A_S<A_L$. The Cartan projections are denoted by $\kappa_S, \kappa_L$.

\subsubsection*{$S$-domination of matrix coefficients}
For the projective unitary representations $\omega,\sigma$, the absolute values of their matrix coefficients are well defined functions on $S$.

By applying the oscillatory domination principle (\autoref{thm: domination osc rep, general LU}) to $[\omega]$, there is some double cover $\wt S\to S$ such that $\omega$ can be normalized to a unitary representation of $\wt S$ (which implies the same for $\sigma$) and moreover a unit $\wt S$-smooth $\wt K_S$-eigenvector $\bfv_0\in\scrV_{\rho}$ with the $S$-domination property. Hence, as functions on $SU$, we have the domination
\begin{equation*}
    \modinn{\omega(su)\bfv_0, \bfv_0} \leq \modinn{\omega(s)\bfv_0,\bfv_0}.
\end{equation*}
Given any $\wt S$-smooth $\wt K_S$-finite vector $\bfw\in \scrV_{\sigma}$, the tensor $\bfv\coloneq\bfv_0\otimes \bfw$ is an $S$-smooth $K_S$-finite vector in $\scrV=\scrV_{\rho}\otimes \scrV_{\sigma}$ with the domination property
\begin{equation}\label{eq ppty: S-dom over SU, in LTD}
    \modinn{\pi(su)\bfv, \bfv} \leq \modinn{\pi(s)\bfv,\bfv}, \quad \text{for all $s\in S,\, u\in U$.}
\end{equation}

\subsubsection*{Uniform decay of reductive induction}
We model the induction from $SU$ to $LU$ on $L/S$ and use the simplified integral formula of matrix coefficients (\autoref{lem: integral form, variant HU to GU}): for any $\phi\in\Cc(G)$, the vector $\bff\coloneq \rmI_{S}^L(\phi, \bfv)\in\scrH$ (see \autoref{subsec: integral form of induced rep}) satisfies
\begin{equation*}
    \inn{\Pi(lu)\bff,\bff} = \iint_{\substack{x\in L\\ s\in S}} \inn{\pi(s)\pi(x^{-1}lul^{-1}x)\bfv, \bfv}\phi(l^{-1}x)\overline{\phi(xs^{-1})} \dif s \dif x,
\end{equation*} 
noting that both $L$ and $S$ are unimodular.
The $S$-domination property \eqref{eq ppty: S-dom over SU, in LTD} yields
\begin{equation*}
    \modinn{\Pi(lu)\bff,\bff} \leq \iint_{\substack{x\in L\\ s\in S}} \modinn{\pi(s)\bfv, \bfv} \norm{\phi(l^{-1}x)\overline{\phi(xs^{-1})}}\dif s \dif x.
\end{equation*}
Applying \autoref{lem: integral decay for compacta} to the integral over $x\in L$, we get the uniform estimate:
\begin{equation}\label{eq intm: decay on LU controlled by int over S}
    \modinn{\Pi(lu)\bff,\bff} \ll_{\phi} e^{-\varrho_{\llie}\kappa_L(l)} \int_{S\cap BlB} \modinn{\pi(s)\bfv, \bfv} \dif s,\qquad \text{for $lu\in LU$,}
\end{equation}
where the compactum $B\Subset L$ depends only on $\phi$.

By applying \autoref{thm: tempered reductive induction} to the the tempered reductive induction $\Pi|_{L}\cong \Ind_S^L(\pi|_S)$, we deduce for the $S$-smooth vector $\bfv\in\scrV$ and any $\varepsilon>0$ the uniform decay in $s\in S$:
\begin{equation}\label{eq intm: uniform decay over S, in LTD}
    \modinn{\pi(s)\bfv,\bfv} \ll_{\bfv,\varepsilon} \bigexp{\varrho_{\llie/\slie}\kappa_S(s) - \frac{1}{2}(1-\varepsilon)\varrho_{\llie}\kappa_S(s)}.
\end{equation}
Feeding back to the estimate \eqref{eq intm: decay on LU controlled by int over S}, we get
the uniform decay in $lu\in LU$:
\begin{equation*}
    \modinn{\Pi(lu)\bff,\bff} \ll_{\bff,\varepsilon} e^{-\varrho_{\llie}\kappa_L(l)} \int_{S\cap BlB} \bigexp{\varrho_{\llie/\slie}\kappa_S(s) - \frac{1}{2}(1-\varepsilon)\varrho_{\llie}\kappa_S(s)} \dif s.
\end{equation*}
The RHS can be bounded above by \autoref{lem: uniform decay of int over H cap BgB, red ind} as one does for reductive induction, whence
\begin{equation}\label{eq intm: final estimate on decay of Pi}
    \modinn{\Pi(lu)\bff,\bff} \ll_{\bff,\varepsilon} \bigexp{-\frac{1}{2}(1-\varepsilon)\varrho_\llie\kappa_L(l)}\ll \Xi^{L}_0(l)^{1-\varepsilon},
\end{equation}
for all $lu\in LU$ and $\varepsilon>0$.
We fix $\phi\in\Cc(G)$ so that $\bff=\rmI(\phi,\bfv_0\otimes \bfw)$ is a nonzero vector. Since $\Pi$ is $LU$-irreducible, \eqref{eq intm: final estimate on decay of Pi} fulfills the condition $(e')$ of \autoref{thm: tempered decay / domination by Xi, equiv def}, whence $\Pi$ is $\Xi^G_0$-dominated, completing the proof of \autoref{thm: LTD, all LU}.\qed

\subsection{Levi-temperedness vs. temperedness}\label{subsec: example non-tempered}
For all amenable groups and some others like $G=\SL_2(\bbR)\ltimes \bbR^2$, any Levi-tempered representation is $G$-tempered (see \emph{e.g.}~\cite[Thm 7.3.9, p.~146]{zimmer1984ergodic}) and hence $\Xi_0^G$-dominated, in which case the LTD property is trivial.

We give an example of a Levi-tempered but non-tempered representation, thereby illustrating the relevance of the LTD property.
\begin{proposition}\label{prop: Levi-tempered non-tempered example, SL2H1}
    Let $(\rho,\scrH_\rho)$ be a Stone--von Neumann representation of the 3-dimensional Heisenberg group $\rmH_3(\bbR)$ and let $(\omega,\scrH_\rho)$ be its projective extension to $G \coloneq \SL_2(\bbR)\ltimes \rmH_3(\bbR)$.
    Then $\left(\omega \otimes (\omega^*|_{\SL_2(\bbR)}),\, \scrH_\rho \otimes \scrH_\rho^*\right)$ 
    is a unitary representation of $G$ which is Levi-tempered but not $G$-tempered.
\end{proposition}
\begin{proof}
    It suffices to prove the same statement for the double cover $\Mp_2(\bbR)\ltimes \rmH_3(\bbR)$.
    Set $U=\rmH_3(\bbR)$, $L=\Mp_2(\bbR)$ and $K<L$ a maximal compact subgroup ($K\cong \SO(2)$).
    The underlying $(\llie,K)$-module of the oscillator representation $\omega|_{L}$ (\emph{cf.}~\cite[\S III.2]{howe-tan1992non-abelian}) shows
    \begin{itemize}
        \item both $\omega|_L,\omega^*|_L$ are almost $\rmL^4$; therefore $\omega\otimes \omega^*$ is $L$-tempered;
        \item $\omega^*|_{L}=\tau^+\oplus \tau^-$ is the sum of two irreducible subrepresentations, the even and odd components; $\tau^+$ is non-tempered and $\tau^-$ is tempered.
    \end{itemize}
    Write $\pi\coloneq \omega\otimes \tau^+$. As $[\rho]$ is $L$-stable, Mackey (\autoref{lem: mackey for alg lie gps}) implies $\pi$ is $LU$-irreducible.

    The strategy is to show that the hypothetical $LU$-temperedness of $\omega\otimes\tau^+$ would force the $L$-temperedness of $\tau^+$. To this end, we first use the Plancherel formula of $U$ to reduce the problem to a weak containment in $\lambda_L\otimes\omega$, and then apply the orthogonality relation of $\rho$ to transfer the CHH estimates from $\lambda_L$ to $\tau$.

    Assume by contradiction that $\pi$ is $LU$-tempered. 
    As $LU$-representations, we have
    \begin{equation}\label{eq ppty: L2(LU) = L2(L) tensor L2(U)}
        \pi\prec \lambda_{LU} \cong \Ind_U^{LU} 1_U \otimes \Ind_L^{LU} 1_L \eqcolon \lambda_{L}\otimes \lambda_{U}.
    \end{equation}
    Let $\setdef{\rho_t: t\in\bbR^{\times}}$ parametrize the equivalence classes of Stone--von Neumann representations of $U$ and let $\omega_t$ be the oscillator extension of $\rho_t$ to $LU$.
    By the Plancherel formula of $U=\rmH_3(\bbR)$ (\emph{cf.}~\cite[Ch~4]{corwin-greenleaf1990representations}), the second factor on RHS of \eqref{eq ppty: L2(LU) = L2(L) tensor L2(U)} can be disintegrated
    \begin{equation*}\label{eq ppty: plancherel formula L2(H1) as rep of SL2H1}
        (\lambda_{U}, \Lspace^2(U)) \cong \int_{\bbR^{\times}} \omega_t \otimes (\omega_t^*|_{L}) \dif\mu(t),\qquad \text{as $LU$-representations.}
    \end{equation*}
    Since every class $[\rho_t]$ forms a single $L$-orbit in $\wh{U}$, since $\lambda_L$ is $U$-trivial and since $LU$ has type I, we deduce that in the support of $\lambda_{LU}$, any irreducible $LU$-representation living on the $L$-orbit $\setdef{[\rho]}$ in $\wh{U}$ must be weakly contained in $\lambda_L\otimes \omega\otimes(\omega^*|_L)$. In particular, $\pi\prec\lambda_L\otimes \omega\otimes(\omega^*|_L)$.
    But since $\lambda_L\otimes (\omega^*|_{L})\approx \lambda_{L}$, we have $\pi\prec \lambda_{L}\otimes \omega$.

    The Stone--von Neumann representation $\rho$ is square-integrable modulo center and thus satisfies the Moore--Wolf--Schur orthogonality relation (\emph{cf.}~\cite[Thm B]{moore-wolf1974square})
    \begin{equation*}
        \int_{U/Z(U)} \inn{\rho(u)\bfv_1,\bfw_1}\overline{\inn{\rho(u)\bfv_2,\bfw_2}}\dif\dot{u} = d(\rho)^{-1} \inn{\bfv_1,\bfv_2}\overline{\inn{\bfw_1, \bfw_2}},
    \end{equation*}
    for any vectors $\bfv_i, \bfw_i\in \scrH_{\rho}$.
    Now for any vectors $\bfv\in\scrH_{\rho}$, $\bfv^*\in\scrH_{\tau^+}^*$ and the coefficient $\inn{\pi(lu)\bfv\otimes \bfv^*, \bfv\otimes \bfv^*} = \inn{\omega(l)\rho(u)\bfv, \bfv}\inn{\tau^+(l)\bfv^*, \bfv^*}$, we deduce
    \begin{equation}\label{eq intm: L2 int over U of coeff of pi}
        \int_{U/Z(U)} \Modofinner{\pi(lu)\bfv\otimes \bfv^*, \bfv\otimes \bfv^*}^2 \dif\dot{u}= d(\rho)^{-1}\Norm{\bfv}^4 \Modofinner{\tau^+(l)\bfv^*,\bfv^*}^2.
    \end{equation}

    Any unit $K$-eigenvector can be approximated by unit $K$-eigenvectors of the form
    \begin{equation}\label{eq def: unit K-eigenvector}
        \xi = \sum_{i=1}^N \alpha_i \bff_i \otimes \bfv_i,\qquad N<\infty,
    \end{equation}
    where $\bfv_i$ are orthonormal $K$-eigenvectors in $\scrH_{\rho}$, $\bff_i\in\rmL^2(L)$ are unit $K$-eigenvectors (but not necessarily orthogonal) and $\sum_{i}\norm{\alpha_i}^2=1$.
    Now
    \begin{equation*}
        \inn{\lambda_L\otimes \omega(lu)\xi,\xi} = \sum_{i,j} \alpha_i\overline{\alpha_j} \inn{\lambda_L(l)\bff_i, \bff_j}
        \inn{\rho(u)\bfv_i, \omega(l^{-1})\bfv_j} .
    \end{equation*}
    By Schur orthogonality and the orthonormality of $\setdef{\bfv_i : 1\leq i \leq N}$, we have
    \begin{equation*}
        \int_{U/Z(U)} \inn{\rho(u)\bfv_{i_1}, \omega(l^{-1})\bfv_{j_1}}\overline{\inn{\rho(u)\bfv_{i_2}, \omega(l^{-1})\bfv_{j_2}}} \dif\dot{u} = d(\rho)^{-1}\delta^{(i_1,j_1)}_{(i_2, j_2)}.
    \end{equation*}
    It follows that
    \begin{align*}
        &\int_{U/Z(U)} \modinn{\lambda_L\otimes \omega(lu)\xi,\xi}^2 \dif\dot{u}\\
        &= \sum_{(i_1, j_1), (i_2, j_2)}  \inn{\lambda_L(l)\alpha_{i_1} \bfv_{i_1}, \alpha_{j_1} \bfv_{j_1}} \overline{\inn{\lambda_L(l)\alpha_{i_2}\bfv_{i_2}, \alpha_{j_2}\bfv_{j_2}}}\\
        & \qquad \times\int_{U/Z(U)} \inn{\rho(u)\bfv_{i_1}, \omega(l^{-1})\bfv_{j_1}}\overline{\inn{\rho(u)\bfv_{i_2}, \omega(l^{-1})\bfv_{j_2}}} \dif\dot{u}\\
        & = d(\rho)^{-1}\sum_{i,j} \norm{\alpha_i\alpha_j}^2 \modinn{\lambda_{L}(l) \bfv_i, \bfv_j}^2.
    \end{align*}
    By the CHH estimates (\autoref{thm chh}), we have therefore
    \begin{equation}\label{eq intm: L2 int over U of coeff of sigma}
    \int_{U/Z(U)} \modinn{\lambda_L\otimes \omega(lu)\xi,\xi}^2 \dif\dot{u}\leq d(\rho)^{-1} \sum_{i,j} \norm{\alpha_i \alpha_j}^2 \Xi_0^L(l)^2 = d(\rho)^{-1}\Xi_0^L(l)^2.
    \end{equation}

    Now we derive a contradiction. Since $\pi \prec \lambda_L\otimes\omega$ with $\pi$ irreducible, the matrix coefficient $\inn{\pi(\cdot)\bfv\otimes \bfv^*, \bfv\otimes \bfv^*}$ of the unit $K$-eigenvector $\bfv\otimes \bfv^*$ can be approximated uniformly on compacta by diagonal ones $\inn{\lambda_L\otimes \omega(\cdot)\xi, \xi}$ formed by unit $K$-eigenvectors $\xi$ of the form \eqref{eq def: unit K-eigenvector}.
    By comparing \eqref{eq intm: L2 int over U of coeff of pi}, \eqref{eq intm: L2 int over U of coeff of sigma} and applying Fatou's lemma, we deduce
    \begin{equation*}
        \modinn{\tau^+(l)\bfv^*, \bfv^*} \ll_{\rho} \Xi_0^L(l),\qquad \text{for all $l\in L$.}
    \end{equation*}
    contradicting the fact that $\tau$ is non-tempered.
    \end{proof}

    \section{Levi-tempered induced representations}\label{sec: levi-tempered}
In this final section, we extend the temperedness characterization of induced representations to nonreductive almost algebraic Lie groups.

Let $G=LU$ be an almost algebraic Lie group and $H=SW$ be a semialgebraic subgroup, respectively with their Levi decompositions. Fix a Cartan decomposition $S=K_S A_S K_S$ and denote by $\kappa_S\colon S\to \alie_S/\wt W_S$ the Cartan projection.

We restate \autoref{mythm: Levi-tempered algebraic induction} to prove. By taking $G$ reductive one obtains \autoref{mythm: tempered induction to reductive}.

\begin{theorem}\label{thm: Levi-tempered algebraic induction}
    For a unitary representation $(\pi, \scrV)$ of $H$, TFAE:
    \begin{enumerate}
        \item{[Levi-tempered induction]} The unitary induction $\Ind_H^G \pi$ is $L$-tempered.
        \item{[uniform decay on Levi]} For any smooth vector $\bfv\in \scrV^\infty$ and $\varepsilon>0$, one has
        \begin{equation*}
            \modinn{\pi(s) \bfv, \bfv} \ll_{\bfv,\varepsilon} \bigexp{\frac{1}{2}(\varrho_{\glie/\hlie}+\varrho_{\ulie}-\varrho_{\hlie})(\kappa_S(s))+\varepsilon\norm{\kappa_S(s)}}, \qquad \text{for all $s\in S$.}
        \end{equation*}
        \item{[weighted $\rmL^{2+}$ on Levi]} For a total subset of $\bfv \in \scrV$, one has
        \begin{equation*}
            \inn{\pi(\cdot)\bfv,\bfv} e^{-\frac{1}{2}(\varrho_{\glie/\hlie}+\varrho_{\ulie}-\varrho_{\wlie})(\kappa_S(\cdot))} \in \rmL^{2+}([S^\circ, S^\circ]).
        \end{equation*}
    \end{enumerate}
\end{theorem}

If $G$ is amenable, then all the three statements are trivially true. Henceforth assume otherwise. In particular, the derived group $[L^\circ, L^\circ]$ has positive real rank.

The Levi decompositions can be chosen so that $S<L$, but $W$ may not be contained in $U$. Nevertheless, as pointed out by Benoist--Kobayashi \cite[Lem~4.8]{benoist-kobayashi2023tempered4}, one can always find a parabolic subgroup $Q=RN$ of $L$ with Levi decomposition, such that $S<R<L$ and $W<NU$. Write $V=NU$, the unipotent radical of $QU$. We thus have a chain of almost algebraic groups
\begin{equation*}
    H=SW < QU = RV < G= LU.
\end{equation*}
By additivity of the spectral growth functions, we have the identity
\begin{equation*}
    \varrho_{\glie/\hlie} + \varrho_{\ulie} - \varrho_{\wlie} = \varrho_{\frakr/\slie} + 2\varrho_{\vlie/\wlie} \quad \text{on $\slie$}.
\end{equation*}

Let $(\pi,\scrV)$ be a unitary representation of $H$. Note that $\Ind_H^G = \Ind^{G}_{QU}\Ind_H^{QU}$ by induction in stages. Thus BK($L\Leftrightarrow Q$) implies the equivalence of statements:
\begin{equation}\label{eq stat: equivalence of temp, in Levi-temp}
    \text{$\Ind_H^G\pi$ is $L$-tempered} \iff \text{$\Ind_H^{QU}\pi$ is $R$-tempered}.
\end{equation}

Denote by $(\lambda_{V/W},\rmL^2(V/W))$ the Koopman representation associated with the adjoint action of $S$ on $V/W$.
Since $\Ind_{H}^{QU} = \Ind_{SV}^{RV}\Ind_{SW}^{SV}$, we have
\begin{equation*}
    \left.\left(\Ind_H^{QU}\pi\right)\right|_{R} \cong \Ind_S^R\left((\Ind^{SV}_{SW}\pi)|_{S}\right) \cong \Ind_{S}^{R}(\pi|_S\otimes \lambda_{V/W}).
\end{equation*}
By the characterization of tempered reductive induction (\autoref{thm: tempered reductive induction} and the variant conditions), TFAE:
\begin{enumerate}[label=$(\roman*)$]
    \item $\Ind_{S}^{R}(\pi|_S \otimes \lambda_{V/W})$ is $R$-tempered.
    \item For any smooth vectors $\bfv\in\scrV^\infty$, $\phi\in\Ccinfty(V/W)$ and any $\varepsilon>0$, we have the uniform decay in $s\in S$:
    \begin{equation*}
        \modinn{\pi(s)\bfv,\bfv}\modinn{\lambda_{V/W}(s)\phi,\phi} \ll_{\bfv,\phi,\varepsilon} \bigexp{\frac{1}{2}(\varrho_{\frakr/\fraks}-\varrho_{\slie})(\kappa_{S}(s))+\varepsilon\norm{\kappa_S(s)}}.
    \end{equation*}
    \item For a total subset of $\bfv\in\scrV$ and for any $\phi\in\Ccinfty(V/W)$, we have
    \begin{equation*}
        \inn{\pi(\cdot)\bfv,\bfv}\inn{\lambda_{V/W}(\cdot)\phi,\phi} e^{-\frac{1}{2}\varrho_{\frakr/\fraks}\kappa_S(\cdot)} \in \rmL^{2+}([S^\circ, S^\circ]).
    \end{equation*}
\end{enumerate}
As observed in \eqref{eq stat: equivalence of temp, in Levi-temp}, condition $(i)$ is equivalent to $(1)$ in \autoref{thm: Levi-tempered algebraic induction}.
The following lemma implies directly the equivalence $(ii)\Leftrightarrow (2)$ and $(iii)\Leftrightarrow (3)$.

\begin{lemma}
    For any nonnegative function $\phi\in\Cc(V/W)$ which is positive near the identity, one has the uniform estimate in $s\in S$:
    \begin{equation*}
        \inn{\lambda_{V/W}(s)\phi,\phi} \asymp_{\phi} e^{-\varrho_{\frakv/\frakw}\kappa_S(s)}.
    \end{equation*}
\end{lemma}
\begin{proof}\renewcommand{\qedsymbol}{}
    The upper bound has been proven in Benoist--Kobayashi \cite[Lem 4.7]{benoist-kobayashi2023tempered4}, whose proof also yields the lower bound. The proof is similar to that of \autoref{lem: est int Ad(L) on Nbar}.
\end{proof}

We conclude the proof of \autoref{thm: Levi-tempered algebraic induction}.\qed

    \section*{Declaration of AI use}
    During the preparation of this work, the author used ChatGPT for literature search, proofreading, and improvements on wording and LaTeX typesetting.

    More specifically, ChatGPT made the following mathematical contribution.
    Within the author's proof strategy, the author investigated the existence of equivariant local sections of reductive homogeneous spaces.
    The author asked GPT-6 to search the literature for relevant results, focusing on reductive algebraic groups. It identified the analytic Luna slice theorem in Aizenbud--Gourevitch \cite[Thm~2.3.17]{aizenbud-gourevitch2009generalized} and applied it to construct the desired sections, thereby supplying the key idea for the proof of \autoref{lem: equivariant retract on to reductive subgroup}. 
    The author used GPT-6 and GPT-6.2 to review the arguments in \autoref{subsec: analytic luna slice}, and GPT-6.3 Astra to identify typos in a nearly final draft.

    \bibliographystyle{plain}
    {\small \bibliography{myreflist.bib}}

    \vspace*{1em}
    \noindent{\scshape Siwei Liang}: LMO, Université Paris-Saclay, Orsay, France\\
    Email: \texttt{siwei.liang@universite-paris-saclay.fr}

\end{document}